\documentclass[11pt]{article}

\newcommand{\susp}{\mathsf s}

\usepackage[margin=.8in,left=.8in]{geometry}
\usepackage{amsmath}
\usepackage{amscd}
\usepackage{lmodern}
\usepackage{amsfonts}
\usepackage{amssymb}
\usepackage{amsthm}
\usepackage{mathtools} 
\usepackage{subcaption}
\usepackage{float}
\usepackage{graphicx}
\usepackage{color}
\usepackage{xcolor}
\usepackage{xfrac}
\usepackage[utf8]{inputenc}
\usepackage[hidelinks]{hyperref}
\hypersetup{pdftitle={The Rational Homotopy Type of a G-Cyclification},pdfauthor={Hisham Sati and Alexander A. Voronov}}
\usepackage[all]{xy}

\usepackage{tikz}
\usepackage{tikz-cd}
\usepackage{lipsum}
\usepackage{adjustbox}
\usetikzlibrary{decorations.pathmorphing,shapes}

\usepackage{extpfeil}

\usepackage[shortlabels]{enumitem}

\usepackage{multirow}

\usepackage{helvet}   

\usepackage{color, colortbl}
\definecolor{Gray}{gray}{0.9}
\definecolor{lightgray}{rgb}{0.9,0.9,0.9}

\definecolor{darkblue}{rgb}{0.05,0.25,0.65}
\definecolor{greenii}{RGB}{20,140,10}

\definecolor{orangeii}{RGB}{200,100,5}

\usepackage{amsmath}

\usepackage{floatflt}  
\usepackage{wrapfig} 
\usepackage{array}     
\newcolumntype{L}[1]{>{\raggedright\let\newline\\\arraybackslash\hspace{0pt}}m{#1}}
\newcolumntype{C}[1]{>{\centering\let\newline\\\arraybackslash\hspace{0pt}}m{#1}}
\newcolumntype{R}[1]{>{\raggedleft\let\newline\\\arraybackslash\hspace{0pt}}m{#1}}

\usepackage{diagbox}  

\makeatletter
\newcommand{\raisemath}[1]{\mathpalette{\raisem@th{#1}}}
\newcommand{\raisem@th}[3]{\raisebox{#1}{$#2#3$}}
\makeatother

\usepackage{tabularx}   

\newdir{> }{{}*!/10pt/@{>}}

\newcommand{\dslash}{/\!\!/}
\providecommand{\sslash}{\dslash}

\makeatletter
\newif\if@sup
\newtoks\@sups
\def\append@sup#1{\edef\act{\noexpand\@sups={\the\@sups #1}}\act}%
\def\reset@sup{\@supfalse\@sups={}}%
\def\mk@scripts#1#2{\if #2/ \if@sup ^{\the\@sups}\fi \else%
  \ifx #1_ \if@sup ^{\the\@sups}\reset@sup \fi {}_{#2}%
  \else \append@sup#2 \@suptrue \fi%
  \expandafter\mk@scripts\fi}
\def\tensor#1#2{\reset@sup#1\mk@scripts#2_/}
\def\multiscripts#1#2#3{\reset@sup{}\mk@scripts#1_/#2%
  \reset@sup\mk@scripts#3_/}
\makeatother

\makeatletter
\newbox\slashbox \setbox\slashbox=\hbox{$/$}
\def\itex@pslash#1{\setbox\@tempboxa=\hbox{$#1$}
  \@tempdima=0.5\wd\slashbox \advance\@tempdima 0.5\wd\@tempboxa
  \copy\slashbox \kern-\@tempdima \box\@tempboxa}
\def\slash{\protect\itex@pslash}
\makeatother

\def\clap#1{\hbox to 0pt{\hss#1\hss}}

\let\oldroot\root
\def\root#1#2{\oldroot #1 \of{#2}}
\renewcommand{\sqrt}[2][]{\oldroot #1 \of{#2}}

\newcommand{\Li}{L_\infty}

\def\co{\colon\thinspace}
\def\coeq{\coloneqq}
\newcommand\noloc{%
  \nobreak
  \mspace{6mu plus 1mu}
  {:}
  \nonscript\mkern-\thinmuskip
  \mathpunct{}
  \mspace{2mu}
}

\newcommand{\cL}{\ensuremath{\mathcal L}}

\newcommand{\bea}{\begin{eqnarray*}}
\newcommand{\eea}{\end{eqnarray*}}

\newcommand{\mc}[1]{\mathcal{#1}}

\def\QQ{\mathbb{Q}}

\def\ZZ{\mathbb{Z}}

\DeclareMathOperator{\Alg}{-\mathbf{Alg}}

\DeclareMathOperator{\cyc}{cyc}
\DeclareMathOperator{\Cyc}{Cyc}

\DeclareMathOperator{\Ext}{Ext}

\DeclareMathOperator{\Ho}{Ho}
\DeclareMathOperator{\Hom}{Hom}
\DeclareMathOperator{\iHom}{hom}
\newcommand{\sHom}{\underline{\Hom}}
\DeclareMathOperator{\id}{id}

\DeclareMathOperator{\Map}{Map}
\DeclareMathOperator{\MC}{MC}

\DeclareMathOperator{\DGCA}{DGCA}

\DeclareMathOperator{\SO}{SO}
\DeclareMathOperator{\Sp}{Sp}
\DeclareMathOperator{\SU}{SU}
\DeclareMathOperator{\Tot}{Tot}
\DeclareMathOperator{\Vect}{-\mathbf{Vect}}

\usepackage{cleveref}

\crefformat{section}{\S#2#1#3} 
\crefformat{subsection}{\S#2#1#3}
\crefformat{subsubsection}{\S#2#1#3}

\newtheorem{theorem}{Theorem}[section]
\newtheorem{lemma}[theorem]{Lemma}
\newtheorem{prop}[theorem]{Proposition}
\newtheorem{cor}[theorem]{Corollary}

\theoremstyle{definition}

\newtheorem{defn}[theorem]{Definition}

\newtheorem{example}[theorem]{Example}

\newtheorem{remark}[theorem]{Remark}

\newcommand{\Spin}{{\rm Spin}}
\newcommand{\String}{{\rm String}}
\newcommand{\Five}{{\rm Fivebrane}}
\newcommand{\Nine}{{\rm Ninebrane}}

\let\PLAINthebibliography\thebibliography
\renewcommand\thebibliography[1]{
  \PLAINthebibliography{#1}
  \setlength{\parskip}{0.5pt}
  \setlength{\itemsep}{0.5pt plus .3ex}
}

\usepackage{amsfonts}

\begin{document}

\setlength{\abovedisplayskip}{4pt}
\setlength{\belowdisplayskip}{4pt}
\setlength{\abovedisplayshortskip}{3pt}
\setlength{\belowdisplayshortskip}{3pt}

\title{The Rational Homotopy Type of a $G$-Cyclification}
\author{Hisham Sati, \; Alexander A. Voronov}
\date{}                                           

\maketitle

\begin{abstract}
The $G$-cyclification $\Map(G,X)\dslash G$ of a space $X$ has been introduced by Braunack-Mayer, the first author, and Schreiber as a right adjoint of the totalization functor, which assigns to a space $Y$ over $BG$ the total space $Y \times_{BG} EG$ of the induced principal $G$-bundle.
In this paper, we construct explicit Quillen and Sullivan models for
the component of the constant map in the $G$-cyclification for a connected Lie group $G$ and a pointed connected nilpotent space $X$
of finite rational type. We prove an algebraic version of the totalization--cyclification adjunction and use the related universality property to show that the proposed algebraic version of the $G$-cyclification is indeed its Quillen $\Li$ model. We obtain
an explicit Sullivan minimal model from the explicit Quillen minimal $\Li$ model by passing to Chevalley--Eilenberg cochains.
Our construction recovers the classical cyclic loop-space model of Vigu\'{e}-Poirrier and Burghelea
and the toroidification model of our earlier work. We illustrate the theory with examples involving
simple compact Lie groups and extend the construction
to higher connected covers of compact Lie groups
when both the group and the target are rationalized
before forming the cyclification.
\end{abstract}


\tableofcontents


\section{Introduction} 

\paragraph{Loop spaces and cyclifications.}
Loop spaces, in all their variations, are ubiquitous in topology. The \emph{based loop space} $\Omega X = \Map_* (S^1, X)$ of a topological space $X$ is the cornerstone of homotopy theory. The \emph{free loop space} $\cL X = \Map (S^1, X)$ has beautiful connections to Hochschild homology 
\cite{Goo85} \cite{BF86}\cite{Jon87}\cite{Lod15} and string topology \cite{CS99}\cite{CJ02}. The \emph{cyclic loop space}, also known as \emph{cyclification}, \emph{equivariant loop space}, or \emph{unparameterized loop space}, $\cL_c X = \cL X \dslash S^1$ is related to cyclic homology \cite{Goo85}\cite{BF86}\cite{Jon87}\cite{Lod15}, K-theory \cite{BF86}\cite{VPB85}, string topology \cite{CS99}, and M-theory and supergravity \cite{FSS17}\cite{SV1}\cite{SV2}.

 \smallskip 
A generalization of this construction to the $k$-torus $T = (S^1)^k$, which we called \emph{toroidification}, $\Map (T, X) \dslash T$, was used in \cite{SV3} (see also \cite{GSS25}) for the purpose of studying its symmetries, motivated by toroidal reductions of M-theory and supergravity. Perhaps the most general construction of an \emph{equivariant mapping space},
\begin{equation}
\label{hquotient}
{\Cyc}_G (X) \coeq \Map (G, X) \dslash G,
\end{equation}
under the name $G$-\emph{cyclification} was discussed for an arbitrary topological group $G$ in \cite{BSS} in the way of a gauge enhancement of M-theory. 
The \emph{homotopy quotient} $\Map (G, X) \dslash G$ in \eqref{hquotient} is taken with respect to the action $(g. \varphi)(h) \coeq \varphi(g^{-1} h)$ and may be defined using the \emph{Borel construction}
$\big(EG \times \Map (G, X)\big)/G$, where $EG \to BG$ is the universal $G$-bundle,
as the quotient by the (anti)diagonal action $(e,\varphi).g \coeq (eg,g^{-1}.\varphi)$ of $G$. It was shown that the functor $\Cyc_G$ is the right adjoint of the \emph{totalization functor}
\begin{equation}
\label{totG}
\Tot_{BG} (Y) \coeq g^*( EG) = Y \times_{BG} EG \; ,
\end{equation}
defined by the pullback of the universal bundle on the category of spaces $g: Y \to BG$ over the classifying space $BG$ and called the \emph{extension of homotopy quotient} $\Ext_G$ in \cite{BSS}:
\begin{equation}
\label{adj}
\begin{tikzcd}
\Tot_{BG} \co \operatorname{Spaces}{/BG} \arrow[r,shift left=.5ex]
&
\operatorname{Spaces} \noloc \operatorname{Cyc}_G \; . \arrow[l,shift left=.5ex]
\end{tikzcd}
\end{equation}
The totalization functor is one of the basic constructions of the theory of principal $G$-bundles. This would be another reason to study its right adjoint, the $G$-cyclification functor $\Cyc_G$, even if it were not interesting on its own (and for applications).

Throughout, $\Map_0(G,X)$ denotes the component of the map constant at the chosen basepoint of $X$.
Its Borel construction is denoted by $\Cyc_G^0(X)$
and fits into the Borel fibration
\[
  \Map_0(G,X)\longrightarrow\Cyc_G^0(X)
  \longrightarrow BG,
\]
whose last arrow we call the \emph{Borel projection}. The passage to the constant component has an important
consequence for the adjunction above. For a pointed connected
space $Y$ over $BG$, a pointed map from $Y$ to $\Cyc_G^0(X)$
over $BG$ corresponds, in the derived setting, to a pointed
map from $\Tot_{BG}(Y)$ to $X$ together with a pointed
nullhomotopy of its restriction to the distinguished fiber
$G$. This explains the importance of retaining the fiber
inclusion in a rational model of totalization.

\vspace{-2mm} 
\paragraph{Rational models of mapping spaces.}
One of the most spectacular applications of rational homotopy theory is the result of M.~Vigu\'{e}-Poirrier and D.~Sullivan \cite{VPS76}\cite{FOT08} which states that a closed simply connected Riemannian manifold whose rational cohomology algebra requires at least two generators has infinitely many closed geodesics. The result is based on a theorem identifying the Sullivan minimal model $M(\cL X)$ of the free loop space $\cL X$ in terms of the Sullivan minimal model $M(X)$ for a simply connected space $X$ of finite $\QQ$-type. We would like to focus on
generalizations of this theorem to other types of loop spaces:
\begin{itemize}
 \setlength\itemsep{-2pt}
\item Identification of $M(\mc{L}_c X)$, where $\mc{L}_c X \coeq \mc{L} X
  \dslash S^1$ is the \emph{cyclic loop space}, also known as
  \emph{cyclification}, \cite{VPB85}. This was useful for computing the rational algebraic K-theory and cyclic homology of $X$.
  \item Identification of $M((\mc{L}^0_c)^k X)$ for the \emph{iterated
  cyclifications} $(\mc{L}^0_c)^k X$, which immediately follows from the
    above, led to the discovery of a hidden $E_k$ symmetry of
    $(\mc{L}^0_c)^k S^4$, thereby extending Iqbal-Neitzke-Vafa's \emph{Mysterious
    Duality} \cite{INV} between dimensional reductions of M-theory and del Pezzo
    surfaces to \emph{Mysterious Triality}, \cite{SV1}.
  \item Identification of $M(\mc{T}^0 X)$, where $\mc{T}^0 X \coeq
    (\mc{L}^0)^k X \dslash T^k$ with $T^k \coeq (S^1)^k$ is the
    \emph{toroidification} of $X$. This was used to describe
    explicit $E_k$ symmetry of $\mc{T}^0 S^4$ as an action on
    $M(\mc{T}^0 S^4)$ of a maximal parabolic subalgebra of the Lie
    algebra of exceptional type $E_k$, \cite{SV3}.
\end{itemize}

\vspace{-2mm} 
We use the term \emph{Quillen model} for a homologically graded
$L_\infty$-model, following \cite{Berglund11,V.RHT}. Models for
function spaces and their components have also been studied in
\cite{Haefliger, BS,BL05,BM08,BFM09,FLS10,LS10, BFM11, BFM13};
see
\cite{Smith10,BFMT20} for surveys.

\paragraph{The two Quillen models.}
We work over $\QQ$. Fix a connected Lie group $G$ and write
$L=L_{BG}$ for its abelian classifying-space model. Fix also a connected nilpotent space $Y$ of finite rational type. For a pointed map
$Y\to BG$ modeled by an $\Li$-morphism $f \colon K\to L$, the sequence
\[
              \susp L\longrightarrow\Tot_L(K)\longrightarrow K
\]
models $G\longrightarrow Y\times_{BG}EG\longrightarrow Y$
(see Theorem \ref{thm:quillen-totalization}).
Here $s$ lowers homological degree by one. The first map identifies the
distinguished fiber, which is needed in applying the adjunction.
The differential on the underlying complex $K\oplus \susp L$ uses the
linear part of $f$; its higher brackets also see the higher Taylor
coefficients of $f$. For morphisms of dg-Lie algebras, Fiorenza and Manetti
\cite{FM07} (and Merkulov \cite{Mer08} for morphisms of $\Li$-algebras) constructed a canonical $L_\infty$-structure
on the shifted mapping cone. In our setting, the target
$L$ is abelian, yet the morphism $f$ may have higher Taylor
coefficients, and the inclusion
$\susp L\hookrightarrow\Tot_L(K)$ models the inclusion
of the distinguished fiber.

Let $X$ be connected nilpotent of finite rational type and let $M$ be a
Quillen model of $X$ \cite{Quillen:RHT}. Our second result (see Theorem \ref{thm:quillen-cyclification}) identifies the pointed rational
fibration over $(BG)_{\QQ}$ associated to
\[
  \Map_0(G,X)\longrightarrow EG\times_G\Map_0(G,X)\longrightarrow BG.
\]
The subscript $0$ denotes the component of the constant map to the
basepoint of $X$. The $L_\infty$-model of the projection is
\[
 \Cyc_L^0(M)=
 \bigl(L\ltimes\iHom_{\ZZ\Vect}(C(\susp L),M)\bigr)_{\geq0}
\; \xrightarrow{\qquad} L\,.
\]
The mixed brackets come from multiplication by primitive elements of
the coalgebra $C(\susp L)$. They record the translation action in the
Borel construction.

In a concurrent paper \cite{FV}, Fellman and the
second author extend this construction to arbitrary
path components of the $G$-cyclification of a
$\QQ$-local nilpotent space of finite rational type.
The corresponding $L_\infty$-models are obtained by
Maurer--Cartan twisting followed by connected truncation.

\vspace{-2mm} 
\paragraph{The Sullivan formula.}
Choose \emph{universal rational characteristic classes
$u_1,\ldots,u_r$ of principal $G$-bundles} which
freely generate
\[
 H^*(BG;\QQ)=\QQ[u_1,\ldots,u_r],
 \qquad |u_i|=d_i+1,
\]
where the $d_i$ are odd.
From a minimal Sullivan model $(S(V),d)$ of $X$,
introduce odd contractions $s_i$ of degree $-d_i$ and retain the
coefficients $s_{i_1}\cdots s_{i_k}v$ of strictly positive degree,
including $v$ itself. Together with the $u_i$ these freely generate
the minimal Sullivan model of $\Cyc^0_G(X)$. Its differential is
\[
 Du_i=0,\qquad Dv=dv+\sum_i u_i s_i v,\qquad Ds_i=-s_iD .
\]
Here the $s_i$ are anticommuting derivations which vanish
on the $u_j$, and contractions of nonpositive degree are
understood to be zero.
The identification of the minimal Sullivan model follows by identifying the generators and differential of the
Chevalley--Eilenberg algebra of the Quillen model. For $G=S^1$ and simply connected $X$, this recovers the
cyclic loop-space model of \cite{VPB85}. For $G$ a torus,
it recovers the toroidification model of \cite{SV3}.

\paragraph{Characteristic classes and the adjunction.}
The universal rational characteristic classes $u_i$
play complementary roles in the Sullivan models of
totalization and cyclification.
For a space $g:Y\to BG$ modeled by a morphism
$\rho:\QQ[u_1,\ldots,u_r]\to N$, the totalization
model is obtained by adjoining the primitive fiber
generators $t_i$ of degrees $d_i$ to $N$, with
differential
\[
 Dt_i=\rho(u_i),
\]
where the cocycles $\rho(u_i)$ represent the
characteristic classes of the principal $G$-bundle
over $Y$ classified by $g$.
In the cyclification model, we adjoin the universal
characteristic classes $u_i$ and the contracted
generators to the minimal Sullivan model of $X$.
The contribution of source translation to the
differential is
\[
 \sum_i u_i s_i.
\]
Thus the same characteristic classes that govern
the differential of the totalization model through
their pullbacks also govern the contribution of
source translation to the cyclification differential.

\paragraph{Applications.}
The Sullivan formula makes transparent the effect of source
translation on the rational homotopy type of the mapping
space. In particular, if the generators of the minimal Sullivan
model of $X$ have degrees at most $N$, then each polynomial
generator of $H^*(BG;\QQ)$ of degree greater than $N$
generates a polynomial algebra that splits off as a tensor
factor of the minimal Sullivan model of $\Cyc_G^0(X)$. We illustrate this phenomenon for classical
and exceptional Lie groups and study its consequences for
the rational Whitehead tower of the orthogonal groups,
including the String, Fivebrane, and Ninebrane groups.

\vspace{-2mm} 
\paragraph{Organization and scope.}
\Cref{sec:quillen-totalization} identifies totalization and its fiber
inclusion. \Cref{sec:quillen-cyclification} proves the connected
cyclification theorem by comparing pointed derived mapping spaces.
Its final subsection records an unrestricted algebraic adjunction;
the topological realization theorem of this paper concerns the
constant component. \Cref{sec:Sullivan} derives the Sullivan models
and proves the generatorwise comparison. \Cref{sec:examples} gives
examples and then treats finite-rank higher connected covers of Lie groups. For a
higher group $K$ our notation is
\begin{equation}\label{eq:rational-only-cyclification}
 \Cyc^{\QQ}_K(X):=\Map_0(K_{\QQ},X_{\QQ})\dslash K_{\QQ}.
\end{equation}
Here the inputs are rationalized before taking the homotopy quotient.
No localization theorem for the mapping space with the original
infinite CW source is assumed. The appendix establishes the simplicial
totalization--cyclification correspondence for augmented Sullivan algebras.

\section{Topological totalization and its Quillen model}
\label{sec:quillen-totalization}

\subsection{The universal bundle and its fiber}
\label{sec:universal-bundle}
We work with pointed spaces of CW type, or with pointed simplicial models. We write $\simeq$ for weak homotopy equivalence and
$\simeq_{\QQ}$ for rational homotopy equivalence.

For $g:(Y,y_0)\to(BG,b_0)$ put
\begin{equation}\label{eq:tot-top-new}
\Tot_{BG}(Y):=Y\times_{BG}EG .
\end{equation}
Consider a principal fibration $EG\to BG$ and choose $e_0$ over $b_0$.
The fiber inclusion $G\to \Tot_{BG}(Y)$ sends $h$ to $(y_0,e_0h)$.
Thus the diagram to be modeled is $G\to \Tot_{BG}(Y)\to Y$, including its
first arrow. Since $EG$ is contractible, $\Tot_{BG}(Y)$ is also the homotopy
fiber of $g$.

For a connected Lie group $G$, the rational cohomology
algebra $H^*(BG;\QQ)$ is polynomial on finitely many
even generators $u_i$ of degrees $d_i+1$.
These generators are universal rational characteristic
classes of principal $G$-bundles. In particular, the
characteristic classes of the principal $G$-bundle
$\Tot_{BG}(Y)\to Y$ classified by $g:Y\to BG$ are
\[
 g^*u_i\in H^{d_i+1}(Y;\QQ).
\]
Maps representing the universal characteristic classes
$u_i$ give a rational equivalence
\[
 BG\longrightarrow\prod_i K(\QQ,d_i+1),
\]
since they induce an isomorphism on rational cohomology
and $BG$ is simply connected.
We choose $L=L_{BG}$ abelian with zero differential and with one
generator $E_i$ in each corresponding homological degree $d_i$,
counted with multiplicity. Then $\MC_\bullet(L)$ realizes this product
and $\MC_\bullet(\susp L)$ realizes its loop group. For an abelian
$L_\infty$-algebra this follows from the abelian Maurer--Cartan
construction, or from \cite[Theorem~1.1]{Berglund11}.

\subsection{Algebraic totalization}
We use homological grading. For a graded vector space $V$, $sV=V[1]$
denotes its desuspension: $v\mapsto sv$ has degree $-1$.
Write $C(K)=(S^c(K[-1]),Q_K)$ for the coaugmented conilpotent
Chevalley--Eilenberg chain coalgebra. We write $S^c(V)$ for the
cofree conilpotent cocommutative coalgebra on $V$. Its concrete
realization is the graded symmetric algebra $S(V)$ with coproduct
extended multiplicatively from $\Delta v=v\otimes1+1\otimes v$.
We use juxtaposition for multiplication in the concrete graded
algebra (for instance, $E_1E_2$) and in the cochain algebra. In
formulas for CE chain inputs, we write $a\odot b$ for the graded
symmetric product of suspended elements, so
$a\odot b=(-1)^{|a||b|}b\odot a$. The notation distinguishes the
roles of the products; it does not change their normalization.
An $\Li$-morphism $f:K\to L$
is a coaugmentation-preserving differential graded coalgebra map
$C(f):C(K)\to C(L)$. We write $\Li\Alg/L$ for algebras with such a
map to $L$, and $\susp L/\Li\Alg$ for algebras with a specified morphism
from $\susp L$. We use degreewise nilpotent models of finite type for
connected nilpotent rational spaces; tensor products in Maurer--Cartan
realization are completed when necessary \cite[\S5]{Berglund11}.

\begin{defn}[Algebraic totalization]\label[definition]{tot}
Let $L$ be abelian, concentrated in positive degrees, with zero differential. Form its
acyclic extension
\[
 0 \longrightarrow \susp L \longrightarrow E_L \xrightarrow{\;\;\pi\;\;}  L \longrightarrow 0,
\]
where $E_L \coloneqq L \oplus \susp L$ as a graded vector space, $d(b+\susp c) \coloneqq \susp b,
\pi(b+\susp c) \coloneqq b$,
and all higher brackets zero. For $f:K\to L$ define
$\Tot_L(K)$ by the pullback in coaugmented differential graded
cocommutative coalgebras
\[
 C(\Tot_L(K))=C(K)\mathop{\times}_{C(L)} C(E_L).
\]
As graded coalgebras this is $C(K)\otimes C(\susp L)$: the quasi-cofree
coalgebra on $L\oplus \susp L$ projects onto the first factor.
Thus the underlying graded vector space of $\Tot_L(K)$ is $K\oplus \susp L$.
The projection to $K$ and the fiber inclusion
$i_K:\susp L\hookrightarrow\Tot_L(K)$ are strict; on chains
$C(i_K)(a)=1\otimes a$.
\end{defn}

The unary bracket, i.e., differential on $\Tot_L(K)$ is $d(x+\susp c)=d_Kx+\susp f_1(x)$. On inputs from
$K$, the additional $\susp L$-part of the codifferential is the suspended
corestriction of $C(f)$; brackets with an $\susp L$ input vanish in arities at least two. Thus for a strict $f$ this is just the desuspended cone with the brackets of $K$. For a general $f$ the construction retains all its Taylor coefficients. For $K=L$ and $f=\id_L$ it gives $E_L$.

\begin{theorem}[Quillen realization of totalization]
\label{thm:quillen-totalization}
Let $G$ be a connected Lie group, $Y$ a connected nilpotent space of
finite rational type, and $f:K\to L_{BG}$ an $\Li$-morphism modeling a pointed map $g:Y\to BG$. Then the sequence
\begin{equation}\label{eq:quillen-totalization-fiber}
  \susp L_{BG}\xrightarrow{\;i_K\;}\Tot_{L_{BG}}(K)\longrightarrow K
\end{equation}
is a Quillen model of $G\to \Tot_{BG}(Y)\to Y$. The identification is natural
in pointed maps over $BG$.
\end{theorem}

\begin{proof}
Put $L = L_{BG}$, $B=\MC_\bullet(L)$, $E=\MC_\bullet(E_L)$ and
$\Gamma=\MC_\bullet(\susp L)$. Since $L$, $E_L$, and $\susp L$ are abelian $L_\infty$-algebras, their Maurer–Cartan $n$-simplices are the cycles of total degree $-1$ in the tensor product with $\Omega_n$. Here
$\Omega_n$ denotes the polynomial differential forms on $\Delta^n$, placed in nonpositive homological degrees. Thus $B$, $E$, and $\Gamma$ are simplicial vector spaces. The strict projection $\pi:E_L\to L$ induces a simplicial linear map $E\to B$ whose kernel is $\Gamma=\mathrm{MC}_\bullet(\susp L)$.
The simplicial linear map $E \to B$ is a Kan fibration  \cite[Proposition~5.4]{Berglund11} with
strict fiber $\Gamma$.
It is surjective on simplices. Indeed, since $L_{-1}=0$, the unique vertex of $B$ is $0$, which lifts to $0\in E$. Then, by the Kan lifting property, this lift extends over each simplex of $B$.
The complex $E_L$ is contractible, so $E$ is contractible. Thus
$E\to B$ is a universal principal $\Gamma$-bundle, with its zero
vertex as the chosen lift. In particular $\Gamma\simeq\Omega B$
as a group up to coherent homotopy. Here $\Gamma$ is viewed as an abelian simplicial group 
with respect to its simplicial vector-space addition.

We claim that there is a natural simplicial isomorphism
\begin{equation}\label{eq:quillen-totalization-pullback}
 \MC_\bullet(\Tot_L(K))
 \ \cong\ \MC_\bullet(K)\mathop{\times}_{\MC_\bullet(L)}\MC_\bullet(E_L).
\end{equation}
To see this, write an element of total degree $-1$ in
$\Tot_L(K)\widehat\otimes\Omega_n$ as $(x,a)$, using the decomposition
$\Tot_L(K)=K\oplus \susp L$. Since the projection to $K$ is strict,
the Maurer--Cartan equation for $(x,a)$ implies that
$x\in\MC_n(K)$. Let $f_*(x)=\MC_n(f)(x)\in\MC_n(L)$.
By the definition of $\Tot_L(K)$, its brackets involving an input
from $\susp L$ vanish in arity at least two, and its operations on inputs
from $K$ contribute $\susp  f_*(x)$ to the $\susp L$-component of the
Maurer--Cartan equation. Thus that component is
\[
d_{\susp L\otimes\Omega_n}a+\susp  f_*(x)=0.
\]
Because the differential of $E_L$ sends $b\in L$ to $\susp b\in \susp L$,
this is also the $\susp L$-component of the Maurer--Cartan equation for
$(f_*(x),a)$ in $E_L\otimes\Omega_n$. Its projection to $L$ is
already satisfied, since $f_*(x)\in\MC_n(L)$.

It follows that $(x,a)\mapsto (x,(f_*(x),a))$ takes values in
$\MC_n(K)\times_{\MC_n(L)}\MC_n(E_L)$. Conversely, an element of
this pullback has the form $(x,(f_*(x),a))$, and the same calculation
shows that $(x,a)\in\MC_n(\Tot_L(K))$. These inverse maps commute
with pullback of polynomial forms, so they define a simplicial
isomorphism.


First, let us explain why the pullback on the right-hand side of \eqref{eq:quillen-totalization-pullback} models $\Tot_{BG} (Y)_\QQ$. As we noted in \Cref{sec:universal-bundle}, $\Tot_{BG}(Y)$ is the homotopy fiber of $g$. It is known that the rationalization of the homotopy fiber may be identified with the homotopy fiber of the rationalized map under standard nilpotence and connectedness assumptions \cite[Proposition 6.2.5]{MP12}. Apply this to the diagram $Y\to BG\leftarrow *$, whose objects are nilpotent and whose homotopy pullback is connected because so are $Y$ and $G$. Since $\MC_\bullet(f)$ models $g_{\QQ}$ and $E\to B$ is a Kan
fibration with contractible total space, the ordinary pullback
$\MC_\bullet(K)\times_B E$ computes this homotopy fiber.


Apply the same comparison to the diagram $\Tot_{BG} (Y) \to Y \leftarrow  \{y_0\}$. On the topological side it induces $G\to\Tot_{BG} (Y)$, using the chosen $e_0$; on the model side it induces $\Gamma\to\MC_\bullet(K)\times_B E$. The latter map is exactly $a\mapsto(0,(0,a))$. Thus the two inclusions correspond by naturality, not merely because their source spaces are rationally equivalent. It also explains the theorem’s naturality claim: the simplicial pullback formula is natural on the chosen models, and the topological identification is natural up to pointed homotopy.
\end{proof}

\section{The Quillen model of connected cyclification}
\label{sec:quillen-cyclification}

\paragraph{Derived mapping spaces.}
Throughout this section, $\mathbf R\Map$ and $\mathbf R\underline{\Hom}$ denote \emph{derived mapping
spaces} (\emph{homotopy function complexes}) in the topological and algebraic settings, respectively;
see \cite[Chs.~16--17]{Hirschhorn03}. The subscript indicates the category in which
the derived mapping space is taken. In particular, for a model category $\mathcal C$
and an object $A$ of $\mathcal C$, the subscripts $\mathcal C/A$ and $A/\mathcal C$ refer to the
slice and coslice categories equipped with their induced model structures.
In the topological setting, we use the usual model structure on spaces, or equivalently
simplicial models, and compute derived mapping spaces by taking a cofibrant replacement of the
source and a fibrant replacement of the target in the appropriate category. In the algebraic setting, 
we use \emph{simplicial frames} \cite[Ch.~16]{Hirschhorn03}. In particular,
\[
 \pi_0\mathbf R\Map_{\mathcal C}(U,V)
 \cong \Hom_{\Ho(\mathcal C)}(U,V),
\]
and similarly for $\mathbf R\underline{\Hom}$.

We write $\Hom$ for ordinary sets of morphisms,
$\iHom$ for internal graded Hom spaces or Hom complexes,
and $\sHom$ for simplicial mapping spaces in the
algebraic setting.

\subsection{The topological adjunction and the constant component}
\label{sec:top-adjunction-proof}
Use the right action on $EG$ and the left action
$(k\cdot\varphi)(h)=\varphi(k^{-1}h)$ on $\Map(G,X)$. Write
$\Tot_{BG} (Y) =Y\times_{BG}EG$, $\Cyc_G(X)=EG\times_G\Map(G,X)$ and
$\Cyc_G^0(X)=EG\times_G\Map_0(G,X)$. Connectedness of $G$ implies
that translations preserve every mapping-space component.

\begin{prop}[Topological totalization--cyclification adjunction]
\label[proposition]{prop:top-adjunction-rigorous}
For a space $g: Y \to BG$ over $BG$, there is a natural equivalence
\begin{equation}\label{eq:top-adjunction-expanded}
 \mathbf R\Map\bigl(\Tot_{BG}(Y),X\bigr)
 \simeq \mathbf R\Map_{/BG}\bigl(Y,\Cyc_G(X)\bigr).
\end{equation}
\end{prop}

\begin{proof}
A map $F:\Tot_{BG}(Y)\to X$ determines a $G$-equivariant map
\[
 \Tot_{BG}(Y)\longrightarrow EG\times\Map(G,X),
 \qquad (y,e)\longmapsto(e,h\mapsto F(y,eh)).
\]
Passing to the quotients by $G$ gives a map
$\widehat F:Y\to\Cyc_G(X)$ over $BG$, given explicitly by
\[
 \widehat F(y)=[e,h\mapsto F(y,eh)],
\]
where $e\in EG$ lies over $g(y)$.
Replacing $e$ by $ek$, for $k\in G$, changes the map
$\varphi (h) := F(y,eh)$ to $k^{-1}\cdot\varphi$,
so the class of $[e,\varphi]$ in $\Cyc_G(X)$ is
independent of the choice of $e$.
Conversely, for $(y,e)\in\Tot_{BG}(Y)$, write
$\widehat F(y)=[e,\varphi]$, with $\varphi$ uniquely
determined by $e$, and set $F(y,e)=\varphi(1_G)$.

Working with simplicial models, we apply the same
correspondence to $Y\times\Delta^n$ over $BG$.
Since
\[
 \Tot_{BG}(Y\times\Delta^n)
 \cong \Tot_{BG}(Y)\times\Delta^n,
\]
we obtain an isomorphism of simplicial mapping spaces
\[
 \Map(\Tot_{BG}(Y),X)
 \cong \Map_{/BG}(Y,\Cyc_G(X)).
\]
Taking $X$ to be a Kan complex, the projection
$\Cyc_G(X)\to BG$ is a Kan fibration. Since all
simplicial sets are cofibrant, these mapping spaces
compute the corresponding derived mapping spaces,
yielding \eqref{eq:top-adjunction-expanded}.
\end{proof}

\begin{prop}[Two restrictions of the adjunction]
\label[proposition]{prop:top-component-correspondence}
Let $Y$ be a pointed connected space over $BG$, and let
$i:G\to\Tot_{BG}(Y)$ be the inclusion of the fiber
over the basepoint of $Y$, as in $\Cref{sec:universal-bundle}$.
Let $c:G\to X$ be the constant map to the basepoint
of $X$. Then there are natural weak equivalences
\begin{align}
 \mathbf R\Map(\Tot_{BG}(Y),X)_{\mathrm{fib},0}
 &\simeq
 \mathbf R\Map_{/BG}(Y,\Cyc_G^0(X)),
 \label{eq:top-connected-unbased}\\
 \mathbf R\Map_{G/\mathrm{Top}_*}(\Tot_{BG}(Y),X)
 &\simeq
 \mathbf R\Map_{\mathrm{Top}_*/BG}(Y,\Cyc_G^0(X)).
 \label{eq:top-connected-based}
\end{align}
Here the subscript $\mathrm{fib},0$ denotes the union
of the path components represented by maps $F$ such that
$F \circ i \simeq c$. The structure maps from $G$ in
\eqref{eq:top-connected-based} are $i$ and $c$.
\end{prop}

\begin{proof}
Under the adjunction of
\Cref{prop:top-adjunction-rigorous}, a map
$F:\Tot_{BG}(Y)\to X$ corresponds to a map
$\widehat F:Y\to\Cyc_G(X)$ over $BG$ satisfying
\[
 \widehat F(y_0)=[e_0,F\circ i].
\]
Since $Y$ is connected, $\widehat F$ takes values
in $\Cyc_G^0(X)$ if and only if $F\circ i$ is
homotopic to $c$. This proves
\eqref{eq:top-connected-unbased}.

Taking $[e_0,c]$ as the basepoint of $\Cyc_G^0(X)$,
we see that $\widehat F$ is pointed if and only if
$F\circ i=c$. Thus the isomorphism of simplicial mapping spaces
in the proof of \Cref{prop:top-adjunction-rigorous}
restricts to an isomorphism
\[
 \Map_{G/\mathrm{Top}_*}(\Tot_{BG}(Y),X)
 \cong
 \Map_{\mathrm{Top}_*/BG}(Y,\Cyc_G^0(X)).
\]
Working with simplicial models and fibrant $X$,
the inclusion $i$ is a cofibration and the projection
$\Cyc_G^0(X) \linebreak[0] \to BG$ is a Kan fibration.
Thus the sources are cofibrant and the targets
are fibrant in the respective categories.
Consequently, these simplicial mapping spaces
compute the corresponding derived mapping spaces,
proving \eqref{eq:top-connected-based}.
\end{proof}

\begin{remark}[A condition versus a chosen homotopy]
\label[remark]{rem:nullhomotopy-vs-component}
In \eqref{eq:top-connected-unbased}, being homotopic
to $c$ is a property of the restriction $F\circ i$.
In contrast, the derived mapping space on the
left-hand side of \eqref{eq:top-connected-based}
is computed, for fibrant $X$, by the ordinary
fiber of
\[
 i^*:\Map_*(\Tot_{BG}(Y),X)
 \longrightarrow \Map_*(G,X)
\]
over $c$. Since $i$ is a cofibration, this fiber
also computes the homotopy fiber of $i^*$. In the path-space model of this homotopy fiber,
a point consists of a pointed map $F$ together
with a chosen pointed homotopy from $F\circ i$ to $c$.
It is this second formulation that corresponds
to maps of Quillen models under $\susp L$.
\end{remark}

\subsection{Algebraic cyclification}
\label{alg-cyc-section}

A conilpotent cocommutative differential graded coalgebra $(C,Q)$ is called \emph{quasi-cofree} 
if its underlying graded coalgebra is cofree conilpotent
(see \cite[\S 1.5.9]{LV12}). Thus it is of the form
\[
C=\bigl(S^c(V),Q\bigr),
\]
where $Q$ is a square-zero coderivation of degree $-1$. The coderivation $Q$ is not required to be induced 
by a differential on $V$, which would be the case of a \emph{cofree} DGCC. In particular, 
the Chevalley--Eilenberg chain coalgebra
\[
C(L) = \bigl(S^c(L[-1]),Q_L\bigr)
\]
of an $L_\infty$-algebra $L$ is a quasi-cofree conilpotent cocommutative differential graded coalgebra.

Let $L$ be a positively graded abelian $\Li$-algebra with zero
differential. The chain coalgebra $C(\susp L)$ is realized by $S(L)$ with
its primitive coproduct. Given an $\Li$-algebra $M$, the internal
Hom space $\iHom_{\ZZ\Vect}(C(\susp L),M)$ has the \emph{convolution $\Li$
structure}, which combines the coproduct of $C(\susp L)$ with the
$\Li$ brackets of $M$.

For $y\in L$, let
\[ \mu_y\colon C(\susp L)\longrightarrow C(\susp L), \qquad a\longmapsto ya \]
denote multiplication by the cogenerator corresponding to $y$ under the identification $C(\susp L)\cong S(L)$. Define
\[ \iota_y z := (-1)^{|y||z|}z\circ\mu_y, \qquad z\in\iHom_{\ZZ\Vect}(C(\susp L),M). \]

\begin{defn}[Algebraic cyclification]
\label{alg-cyc}
Define the \emph{algebraic $L$-cyclification} functor
  \begin{align*}
    \Cyc_L \co \Li\Alg & \; \longrightarrow \; \Li\Alg/L,\\[-2pt]
    M  \quad &\; \longmapsto \; L \oplus \iHom_{\ZZ \Vect} (C(\susp L), M) \, ,
\end{align*}
where the $\Li$ structure on the direct sum $L \oplus \iHom_{\ZZ \Vect} (C(\susp L), M)$ is described as follows:
\begin{align*}
d(y_1+z_1) &\coeq d z_1\,,
\\
[y_1 + z_1, y_2 + z_2] &\coeq [z_1, z_2]_{\iHom} + \iota_{y_1} z_2 - (-1)^{\overline{y_2}\, \overline{z_1} } \iota_{y_2} z_1 \,,
\\
[y_1 + z_1, \dots, y_n + z_n] & \coeq [z_1, \dots, z_n]_{\iHom}
\;\;\textrm{for}\; n \ge 3, 
\end{align*}
where $y_1, \dots, y_n \in L$ and $z_1, \dots, z_n \in \iHom_{\ZZ \Vect} (C(\susp L), M)$.
\end{defn}

The suspended operations determine a coderivation
on $C(\Cyc_L(M))$ \cite{Manetti}.
If $q_j$ is the suspended $j$-ary operation and the $b_i$ are
homogeneous suspended inputs, this rule reads
\[
 Q(b_1\odot\cdots\odot b_n)=
 \sum_{j=1}^n\ \sum_{\sigma\in\mathrm{Sh}(j,n-j)}
 \epsilon(\sigma)\,q_j(b_{\sigma(1)}\odot\cdots\odot b_{\sigma(j)})
 \odot b_{\sigma(j+1)}\odot\cdots\odot b_{\sigma(n)} \,,
\]
where $\odot$ is the graded symmetric multiplication (cf. Lemma \ref{lem:qs-koszul-partition}).
Only $q_2$ has a mixed term. Its action on the convolution is
by derivations because multiplication by a primitive in $C(\susp L)$
is a coderivation, as verified in \eqref{eq:qs-mu-coderivation}.

\begin{remark}[Convolution models and the fiber condition]
The convolution algebra $\iHom_{\ZZ\Vect}(C(\susp L), \linebreak[0] M)$ is used to
model mapping spaces through its Maurer--Cartan realization, under the
finite-type and nilpotence or completeness hypotheses of \cite{Berglund11}.
This interpretation does not make it a cartesian internal Hom in the
category with coaugmentation-preserving $L_\infty$-morphisms. In that
category, currying requires a specified fiber map, as in
\Cref{MainAlgebraicThm} below.
\end{remark}

\subsection{Algebraic totalization--cyclification correspondence}
\label{sssec:connected-totalization-cyclification-correspondence}

We now construct the connected algebraic cyclification and establish the relative
correspondence used to identify its rational homotopy type. Throughout,
$L$ is an abelian $L_\infty$-algebra concentrated in positive homological
degrees, with zero differential. Write
\[
 \Cyc_L(M)=L\oplus \iHom_{\ZZ\Vect}(C(\susp L),M),
\]
with the convolution and mixed contraction brackets of \Cref{alg-cyc}.

For a homologically graded $L_\infty$-algebra $A$, its \emph{connected
truncation} is the subalgebra $A_{\geq0}$ given by
(cf. \cite[\S 4]{Berglund11}:)
\[
 (A_{\geq0})_n=
 \begin{cases}
 A_n,&n>0,\\
 \ker(d\colon A_0\to A_{-1}),&n=0,\\
 0,&n<0.
 \end{cases}
\]
Its differential and brackets are restricted from $A$. The kernel in
degree zero ensures that this is a subcomplex. We call an
$L_\infty$-algebra \emph{connected} if it is concentrated in nonnegative
homological degrees.

\begin{defn}[Connected algebraic cyclification]
\label{def:connected-algebraic-cyclification}
For a connected $L_\infty$-algebra $M$, set
\[
 \Cyc_L^0(M)=\bigl(\Cyc_L(M)\bigr)_{\geq0}.
\]
Its structure morphism to $L$ is the restriction of the projection
$\Cyc_L(M)\to L$.
\end{defn}

Since $L$ is positively graded and the differential vanishes on $L$,
\begin{equation}\label{eq:connected-cyc-splitting}
 \Cyc_L^0(M)=L\oplus \iHom_{\ZZ\Vect}(C(\susp L),M)_{\geq0}
\end{equation}
as graded vector spaces, with the semidirect $L_\infty$-structure
restricted from \Cref{alg-cyc}. In particular, for homogeneous $y\in L$,
the contraction $\iota_y$ has positive degree $|y|$ and satisfies
$d\iota_y=(-1)^{|y|}\iota_y d$, so it preserves $\iHom_{\ZZ\Vect}(C(\susp L),M)_{\geq0}$.

Write $\susp L/\Li\Alg$ for the category of $L_\infty$-algebras under $\susp L$
and $\Li\Alg/L$ for the category of $L_\infty$-algebras over $L$.
We denote their objects by the underlying algebras, with their structure
morphisms understood. If $K\in\Li\Alg/L$ has structure morphism
$f\colon K\to L$, then $\Tot_L(K)$ is an object of
$\susp L/\Li\Alg$ via its distinguished fiber inclusion
\[
 i_K\colon \susp L\longrightarrow\Tot_L(K),\qquad
 C(i_K)(a)=1\otimes a
\]
under $C(\Tot_L(K))\cong C(K)\otimes C(\susp L)$.
Equip $M$ with the zero structure morphism $\susp L\to M$.
Thus the coslice condition is
\[
 \Hom_{\susp L/\Li\Alg}(\Tot_L(K),M)
 =\big\{\Phi\colon\Tot_L(K)\to M\mid\Phi i_K=0\big\},
\]
where every Taylor coefficient of $\Phi$ must vanish on inputs entirely
in $\susp L$.

\begin{theorem}[Connected totalization--cyclification correspondence]
\label{MainAlgebraicThm}
Let $K$ and $M$ be connected $L_\infty$-algebras, with structure morphisms
as above.

\vspace{-2mm} 
\begin{enumerate}[\bf (i)]
\itemsep=-2pt
\item There is a natural bijection
\begin{equation}\label{eq:connected-currying}
 \Hom_{\susp L/\Li\Alg}\big(\Tot_L(K),M\big)
 \cong \Hom_{\Li\Alg/L}\big(K,\Cyc_L^0(M)\big).
\end{equation}
Thus $\Cyc_L^0(M)$ represents the functor
\[
 K\longmapsto\Hom_{\susp L/\Li\Alg}\big(\Tot_L(K),M\big)
\]
on the opposite of the full subcategory of connected objects of
$\Li\Alg/L$.
\item If $C(\susp L)$ is finite-dimensional, the bijection extends to a natural
isomorphism of simplicial sets
\begin{equation}\label{eq:relative-simplicial-currying}
 \underline{\Hom}_{\susp L/\Li\Alg}\big(\Tot_L(K),M\big)
 \cong \underline{\Hom}_{\Li\Alg/L}\big(K,\Cyc_L^0(M)\big).
\end{equation}
Here an $n$-simplex on the left is an $L_\infty$-morphism
$\Phi\colon\Tot_L(K)\to\Omega_n\otimes M$ satisfying
$\Phi i_K=0$. An $n$-simplex on the right is an $L_\infty$-morphism
$\Psi\colon K\to\Omega_n\otimes\Cyc_L^0(M)$ satisfying
\[
 (1\otimes p)\Psi=1\otimes f,
 \qquad p\colon\Cyc_L^0(M)\longrightarrow L.
\]
The fiber map and the projection to $L$ are fixed throughout the simplex.
\end{enumerate}
\end{theorem}

\begin{proof}
\textbf{(i)} The Chevalley--Eilenberg coalgebra of the totalization is
\[
 C(\Tot_L(K))=C(K)\underset{C(L)}{\times}C(L\oplus \susp L).
\]
Its underlying graded coalgebra is $C(K)\otimes C(\susp L)$. The differential
is the sum of the differential on $C(K)$ and the twisting coderivation
determined by all Taylor coefficients of $f$; the differential on
$C(\susp L)$ is zero.

Let $\Phi\colon\Tot_L(K)\to M$ satisfy $\Phi i_K=0$,
and let
\[
 \varphi\colon C(K)\otimes C(\susp L)\longrightarrow M[-1]
\]
be the corestriction of $C(\Phi)$. Currying gives
\[
 \widetilde\varphi\colon C(K)\longrightarrow \iHom_{\ZZ\Vect}(C(\susp L),M)[-1],\qquad
 \widetilde\varphi(x)(a)=\varphi(x\otimes a).
\]
The coslice condition is exactly what makes the curried map
coaugmentation-preserving:
\[
 \Phi i_K=0
 \quad\Longleftrightarrow\quad
 \varphi(1\otimes a)=0\quad\text{for all }a\in C(\susp L)
 \quad\Longleftrightarrow\quad\widetilde\varphi(1)=0.
\]
Also denote the corestriction of $C(f)$ by
$f\colon C(K)\to L[-1]$. Since $f(1)=0$, the map
\[
 \psi=f+\widetilde\varphi\colon C(K)\longrightarrow
 L[-1]\oplus \iHom_{\ZZ\Vect}(C(\susp L),M)[-1]
\]
extends uniquely to a coaugmented graded coalgebra map
$C(\Psi)\colon C(K)\to C(\Cyc_L(M))$ whose projection to $C(L)$
is $C(f)$.

Compatibility with the differentials may be checked after corestriction
to the cogenerators. The terms coming from the brackets of $M$ before currying, i.e. on the left-hand side of \eqref{eq:connected-currying}, become on the right-hand side
the convolution brackets
\[
 \ell_n^{\iHom}(z_1,\ldots,z_n)(a)
 =\sum_{(a)}\epsilon\,
   \ell_n^M(z_1(a_{(1)}),\ldots,z_n(a_{(n)})),
\]
where $\Delta^{(n-1)}a=\sum_{(a)}a_{(1)}\otimes\cdots\otimes a_{(n)}$
and $\epsilon$ is the Koszul sign. The terms coming from $K$ before currying become
precomposition with $Q_K$ after. Finally, before currying, the twisting coderivation applies a
Taylor coefficient of $f$ to some of the $K$ inputs and multiplies the
$C(\susp L)$ factor by the corresponding cogenerator. Under currying this
becomes the contraction $\iota_y$ of \Cref{alg-cyc}, producing the mixed
binary-bracket terms. Consequently,
\[
 Q_M C(\Phi)=C(\Phi)Q_{\Tot}
 \quad\Longleftrightarrow\quad
 Q_{\Cyc}C(\Psi)=C(\Psi)Q_K.
\]
Thus $\Psi$ is an $L_\infty$-morphism over $L$.

Connectedness of $K$ now gives a unique factorization through
$\Cyc_L^0(M)$. Indeed, the $n$th Taylor coefficient of a morphism from
$K$ to any $L_\infty$-algebra $A$ has degree $n-1$, so its values have
nonnegative degree. Degree-zero values can occur only in the linear
coefficient on $K_0$ and are cycles by the chain-map identity. Hence
every such morphism factors uniquely through $A_{\geq0}$.

Conversely, a morphism $\Psi\colon K\to\Cyc_L^0(M)$ over
$L$ has corestriction $f+\widetilde\varphi$ with
$\widetilde\varphi(1)=0$. Uncurrying produces $\varphi$ vanishing on
$1\otimes C(\susp L)$. It extends uniquely to $C(\Phi)$, and the same
differential calculation shows that $\Phi$ is an $L_\infty$-morphism
with $\Phi i_K=0$. The constructions are inverse and natural.

\textbf{(ii)} Let $\Omega_\bullet$ be the simplicial DGCA of polynomial
forms, with cohomological form degree $r$ placed in homological degree
$-r$. Repeat the currying calculation with $\Omega_n\otimes M$ as
target. The calculation preceding the connected factorization in
\textup{(i)} does not require connectivity of the target.
Finite-dimensionality of $C(\susp L)$ gives
\[
 \iHom_{\ZZ\Vect}(C(\susp L),\Omega_n\otimes M)\cong\Omega_n\otimes \iHom_{\ZZ\Vect}(C(\susp L),M).
\]
The corresponding identification over the fixed base is
\begin{equation}\label{eq:fixed-base-scalar-extension}
 \Cyc_L(\Omega_n\otimes M)
 \cong L\underset{\Omega_n\otimes L}{\times}
             (\Omega_n\otimes\Cyc_L(M)),
\end{equation}
where $L\to\Omega_n\otimes L$ sends $y$ to $1\otimes y$.
The pullback has underlying graded vector space
$L\oplus(\Omega_n\otimes \iHom_{\ZZ\Vect}(C(\susp L),M))$ and the same brackets as the left
side. Thus currying gives a morphism
$K\to\Omega_n\otimes\Cyc_L(M)$ with projection
$1\otimes f$.

This morphism factors through $\Omega_n\otimes\Cyc_L^0(M)$.
To see this, put $A=\Cyc_L(M)$. A Taylor coefficient on connected $K$
has nonnegative total output degree. Since forms have nonpositive
homological degrees, no coefficient in $A_j$ with $j<0$ can occur.
A coefficient in $A_0$ can occur only in form degree zero, in the
linear coefficient on $K_0$; the component of the chain-map equation
in $\Omega_n^0\otimes A_{-1}$ makes it a cycle in $A_0$.
Uncurrying reverses this construction, and compatibility with faces and
degeneracies proves \eqref{eq:relative-simplicial-currying}.
\end{proof}

The finite-dimensional hypothesis in \Cref{MainAlgebraicThm}(ii) holds
when $L$ is finite-dimensional and concentrated in odd degrees, as for
the rational model of $BG$ of a  connected Lie group. For completed
tensor products, the same proof applies whenever the natural map
\begin{equation}
\label{eq:scalar-extension-hypothesis}
 \Omega_n\widehat\otimes\iHom_{\ZZ\Vect}\big(C(\susp L),M\big)
 \xrightarrow{\qquad}
 \iHom_{\ZZ\Vect}\big(C(\susp L),\Omega_n\widehat\otimes M \big)
\end{equation}
is an isomorphism for every $n$; degreewise finite type alone does not
establish this condition on the chosen completions.

\begin{remark}[Untruncated correspondence]
Stopping the proof of \Cref{MainAlgebraicThm}(i) before connected
truncation gives
\begin{equation}\label{eq:relative-currying}
 \Hom_{\susp L/\Li\Alg}\big(\Tot_L(K),M\big)
 \cong\Hom_{\Li\Alg/L}\big(K,\Cyc_L(M)\big)
\end{equation}
without requiring $K$ or $M$ to be connected. Both formulations equip
$M$ with the zero map from $\susp L$. They express relative representability,
rather than an adjunction on the entire coslice category with arbitrary
structure maps. Coaugmentation of $C(\Phi)$ alone only forces
$\varphi(1\otimes1)=0$; the coslice condition supplies the vanishing on
all of $1\otimes C(\susp L)$ required by currying.
When $K$ is connected, every $L_\infty$-morphism from $K$ to $\operatorname{Cyc}_L(M)$ factors 
uniquely through its connected truncation. Consequently, the inclusion
$\operatorname{Cyc}_L^0(M)\hookrightarrow\operatorname{Cyc}_L(M)$ induces a bijection on
the corresponding Hom-sets from connected objects over $L$, and the untruncated correspondence
specializes to \Cref{MainAlgebraicThm}. This does not identify the two target algebras: 
connected test objects detect only their connected truncations.
\end{remark}

\begin{prop}[Preservation of quasi-isomorphisms]
\label{prop:totalization-cyclification-quasi-isomorphisms}
On connected $L_\infty$-algebras, $\Tot_L$ and $\Cyc_L^0$ preserve
$L_\infty$-quasi-isomorphisms.
\end{prop}

\begin{proof}
For an $\Li$-quasi-isomorphism $F\colon K\to K'$ over $L$,
the linear coefficient of $\Tot_L(F)$ is $F_1\oplus\id_{\susp L}$.
The short exact sequences of complexes
\[
 0\longrightarrow \susp L\longrightarrow\Tot_L(K)\longrightarrow K
 \longrightarrow0
\]
and their analogues for $K'$ show that this is a quasi-isomorphism.
For an $\Li$-quasi-isomorphism $U\colon M\to N$, the linear
coefficient of the untruncated cyclification morphism is
\[
 \Cyc_L(U)_1=\id_L\oplus\iHom_{\ZZ\Vect}\big(C(\susp L),U_1\big).
\]
Over $\QQ$, an acyclic complex is contractible, so the full algebraic
Hom complex $\iHom(C(\susp L),-)$ preserves quasi-isomorphisms.
Connected truncation preserves homology in nonnegative degrees and has
no negative homology. Restricting to connected truncations therefore
shows that $\Cyc_L^0(U)$ is a quasi-isomorphism.
\end{proof}

For continuous Hom complexes in a completed category, the analogous
argument requires quasi-isomorphisms on the filtration quotients and
an exact inverse-limit construction; completeness alone does not suffice.

For passage to derived mapping spaces, we use the Quillen--Hinich model
structure on coaugmented conilpotent cocommutative dg-coalgebras
\cite{Hinich.1998.dcafs,Vallette.2020.htoha}. Its cofibrations are
monomorphisms, and its weak equivalences are the maps sent to
quasi-isomorphisms by the Lie cobar functor. On quasi-cofree
Chevalley--Eilenberg coalgebras, these weak equivalences correspond to
$L_\infty$-morphisms whose linear coefficients are quasi-isomorphisms.
We write $\Ho(\susp L/\Li\Alg)$ and $\Ho(\Li\Alg/L)$ for the localizations
of the coslice and slice categories at these quasi-isomorphisms.
These are localizations of the relative categories themselves.

We compute the derived mapping spaces
$\mathbf R\underline{\Hom}$ of $L_\infty$-algebras
using their Chevalley--Eilenberg coalgebras in
this model category, and similarly in the
corresponding slice and coslice model categories.
For this purpose, we use simplicial frames \cite[Ch.~16]{Hirschhorn03}
constructed from polynomial differential forms,
as explained in the proof below.

\begin{cor}[Connected derived correspondence]
\label{cor:relative-derived-representability}
Let $K$ and $M$ be as in \Cref{MainAlgebraicThm} and suppose that
$C(\susp L)$ is finite-dimensional. There is a natural weak equivalence
\begin{equation}\label{eq:relative-derived-currying}
 \mathbf R\underline{\Hom}_{\susp L/\Li\Alg}\big(\Tot_L(K),M\big)
 \simeq
 \mathbf R\underline{\Hom}_{\Li\Alg/L}\big(K,\Cyc_L^0(M)\big).
\end{equation}
Consequently,
\[
 \Hom_{\Ho(\susp L/\Li\Alg)}\big(\Tot_L(K),M\big)
 \cong
 \Hom_{\Ho(\Li\Alg/L)}\big(K,\Cyc_L^0(M)\big).
\]
Thus $\Cyc_L^0(M)$ represents the corresponding functor on the
connected objects of the localized slice category.
\end{cor}

\begin{proof}
We verify that the simplicial sets in
\eqref{eq:relative-simplicial-currying} compute the relative derived
mapping spaces. Quasi-cofree Chevalley--Eilenberg coalgebras are
fibrant, and a morphism between them is a fibration if its linear
coefficient is surjective
\cite[Theorem~4.2 and Proposition~4.4]{Vallette.2020.htoha}.
All coalgebras are cofibrant. Moreover, $C(i_K)$ is injective, so
$C(\Tot_L(K))$ is cofibrant under $C(\susp L)$. The projection
$C(\Cyc_L^0(M))\to C(L)$ is a fibration, so its source is fibrant
in the slice over $C(L)$.

Polynomial forms give \emph{simplicial frames} $C(\Omega_\bullet\otimes A)$:
the inclusion of constants is a weak equivalence, and restriction to
the boundary of a simplex is surjective on the linear coefficients of
the matching maps. Thus these resolutions are homotopically constant
and Reedy fibrant. Under $C(\susp L)$, equip the frame for $M$ with the zero
structure map. Over $C(L)$, use the relative frame
\[
 C(L)\underset{C(\Omega_\bullet\otimes L)}{\times}
 C(\Omega_\bullet\otimes\Cyc_L^0(M)).
\]
Its linear coefficients are
$L\oplus(\Omega_\bullet\otimes \iHom_{\ZZ\Vect}(C(\susp L),M)_{\geq0})$; the same restriction
and contraction properties of polynomial forms verify the frame
conditions in the slice.
Mapping the indicated cofibrant sources into these frames gives
exactly the simplicial sets in \eqref{eq:relative-simplicial-currying}.
The zero fiber map and the pullback frame fix
$\Phi i_K=0$ and $p\Psi=f$ throughout every simplex. Thus
\eqref{eq:relative-simplicial-currying} computes the relative derived
mapping spaces with both structures fixed.
Their isomorphism proves \eqref{eq:relative-derived-currying}; taking
$\pi_0$ gives the asserted bijection on homotopy categories.
\end{proof}

The completed version requires both
\eqref{eq:scalar-extension-hypothesis} and relative frames computing
the completed derived mapping spaces. Preservation of quasi-isomorphisms
alone does not establish the derived correspondence.

\paragraph{The component of the constant map.}
When $\Cyc_L(M)$ is nilpotent or suitably complete, the
component-truncation theorem for Maurer--Cartan realization
\cite[Corollary~1.3 and the complete extension in \S 5]{Berglund11}
together with the natural equivalence of the Deligne--Getzler complex and the Maurer--Cartan nerve gives
\begin{equation}\label{eq:cyc-zero-realization}
 \MC_\bullet\big(\Cyc_L^0(M)\big)
 \simeq\MC_\bullet\big(\Cyc_L(M)\big)_0\,.
\end{equation}
Here the subscript denotes the component containing zero. No
Maurer--Cartan twist is needed, since the distinguished element is
already zero.

On Chevalley--Eilenberg coalgebras, the connected construction is
\[
 C(\Cyc_L^0(M))
 \cong\Bigl(C(L)\otimes C(\iHom_{\ZZ\Vect}\big(C(\susp L),M)_{\geq0}\big),\ Q_{\mathrm{conv}}+Q_{\mathrm{mix}}\Bigr).
\]
The tensor product describes the underlying graded coalgebra, $Q_{\mathrm{conv}}$
extends the Chevalley--Eilenberg differential on $\iHom_{\ZZ\Vect}(C(\susp L),M)_{\geq0}$, and
$Q_{\mathrm{mix}}$ is determined by the mixed binary brackets.
The projection to $L$ and its section $y\mapsto y+0$ are strict
$L_\infty$-morphisms. The splitting retains the mixed binary brackets.

\subsection{Nilpotence and rationalization}
\label{sec:top-nilpotence}

We use the standard notion of a nilpotent space: its
fundamental group is nilpotent and acts nilpotently on its higher
homotopy groups; see \cite{Hilton82} for background.


\begin{prop}[Nilpotence and rationalization of connected cyclification]
\label[proposition]{prop:cyc-nilpotent}
Let $G$ be a connected Lie group and $X$ a connected
nilpotent CW space of finite rational type.
Then $\Map_0(G,X)$ and $\Cyc_G^0(X)$ are nilpotent
spaces of finite rational type. Postcomposition with
the rationalization map $X\to X_{\QQ}$ induces
a rationalization
\[
  \Map_0(G,X)\longrightarrow\Map_0(G,X_{\QQ})
\]
and a rational equivalence
\[
  \Cyc_G^0(X)\longrightarrow\Cyc_G^0(X_{\QQ}).
\]
\end{prop}
\begin{proof}
By Iwasawa's theorem \cite{Iwasawa49}, a connected Lie group
$G$ is homotopy equivalent to a maximal compact subgroup and
thus has the homotopy type of a finite CW complex.
By the localization theorem 
\cite{HMR75} and its free-map treatment 
\cite{HMRS78} (see also \cite[\S3]{Smith10}),
each component of $\Map(G,X)$ is nilpotent, and
postcomposition with $X\to X_{\QQ}$ rationalizes
each component. In particular, this applies to the
component $\Map_0(G,X)$ of the constant map.
Finite rational
type can also be seen from the mapping model of \cite{Berglund11}:
the rational cochains of $G$ have the finite exterior model dual to
$C(\susp L)$, so their convolution with a finite-type target model is
finite-dimensional in each degree. As $BG$ is simply connected, the
total space of the Borel fibration with this connected nilpotent fiber
is nilpotent \cite[Ch.~II]{HMR75}.
The rational Serre spectral sequence of the Borel
fibration shows that $\Cyc_G^0(X)$ is of finite
rational type. Finally, comparison of the rational
Serre spectral sequences of the Borel fibrations
\[
\begin{array}{ccccc}
\Map_0(G,X)&\longrightarrow&\Cyc_G^0(X)&\longrightarrow&BG\\
\downarrow&&\downarrow&&\Vert\\
\Map_0(G,X_{\mathbb Q})&\longrightarrow&
\Cyc_G^0(X_{\mathbb Q})&\longrightarrow&BG
\end{array}
\]
gives the asserted rational
equivalence, since the induced map is the identity
on the base and a rationalization on the fiber.
\end{proof}

\subsection{Realization over the rational classifying space}
\label{sec:topology-from-derived-new}
We first spell out the relative comparison needed to apply
\eqref{eq:relative-derived-currying}. Realizations and mapping
spaces in the next lemma are pointed; the zero vertex of a
Maurer--Cartan nerve is its basepoint.

\begin{lemma}[Relative mapping-space comparison]
\label[lemma]{lem:quillen-relative-nerve}
Let $U$, $V$, and $T$ be connected, degreewise nilpotent
$L_\infty$-algebras of finite type.
Maurer--Cartan realization induces the following natural
weak equivalences of derived mapping spaces.
\vspace{-2mm} 
\begin{enumerate}[\bf (i)]
\item For $L_\infty$-morphisms $U\to T$ and $V\to T$,
\[
 \mathbf R\underline{\Hom}_{\Li\Alg/T}(U,V)
 \simeq
 \mathbf R\Map_{\mathrm{Top}_*/\MC_\bullet(T)}
 \bigl(\MC_\bullet(U),\MC_\bullet(V)\bigr).
\]

\item For $L_\infty$-morphisms $T\to U$ and $T\to V$,
\[
 \mathbf R\underline{\Hom}_{T/\Li\Alg}(U,V)
 \simeq
 \mathbf R\Map_{\MC_\bullet(T)/\mathrm{Top}_*}
 \bigl(\MC_\bullet(U),\MC_\bullet(V)\bigr).
\]
\end{enumerate}
\end{lemma}

\begin{proof}
We first establish the absolute comparison
\begin{equation}\label{eq:absolute-comparison}
 \mathbf R\underline{\Hom}_{\Li\Alg}(U,V)
 \simeq
 \mathbf R\Map_{\mathrm{Top}_*}
 \bigl(\MC_\bullet(U),\MC_\bullet(V)\bigr).
\end{equation}
The comparison map is given by evaluation of Taylor
coefficients. To see that it is a weak
equivalence, first allow a twisting cochain on the whole of $C(U)$,
including its value on $1$. With simplex coefficients the resulting
simplicial set is
$\MC_\bullet(C^\bullet_{\mathrm{CE}}(U)\widehat\otimes V)$.
More explicitly, see \cite[proof of Theorem~6.3]{Berglund11}, we use the tower of quotients
$V/V_{\geq r}$, $r\geq1$, where
\[
 (V_{\geq r})_k=
 \begin{cases}
 V_k,& k>r,\\
 \ker(d\colon V_r\to V_{r-1}),& k=r,\\
 0,& k<r.
 \end{cases}
\]
Since $V$ is connected, degreewise nilpotent and
of finite type, the $V_{\geq r}$ are $L_\infty$-ideals
with finite-dimensional nilpotent quotients, and
\[
 C^\bullet_{\mathrm{CE}}(U)\widehat\otimes V
 =
 \varprojlim_r
 \Bigl(C^\bullet_{\mathrm{CE}}(U)\otimes
 \big(V/V_{\geq r}\big)\Bigr).
\]
Indeed, on a finite-dimensional nilpotent quotient of $V$ this is
the tensor--Hom identification for the degreewise finite coalgebra
$C(U)$; passing to the complete tensor product gives the assertion.
Evaluation at $1$ gives a Kan fibration to $\MC_\bullet(V)$, induced
by the augmentation of $C^\bullet_{\mathrm{CE}}(U)$. Its fiber at zero
is the polynomial-form mapping space of ordinary, coaugmentation-
preserving $L_\infty$-morphisms. For a fixed homogeneous coalgebra input only
finitely many target degrees contribute in simplex degree $n$,
since polynomial forms have form degree at most $n$. Hence the
inverse limit gives exactly the Taylor-coefficient frame used above.

The realization unit from $C^\bullet_{\mathrm{CE}}(U)$ to the polynomial
forms on $\MC_\bullet(U)$ is a quasi-isomorphism for these connected
nilpotent finite-type models \cite{Bousfield-Gugenheim,Berglund11}.
This and the evaluation theorem of
\cite[Propositions~5.4, 6.1 and Theorem~6.6]{Berglund11}
identify the total space, by a weak equivalence, with the unbased
mapping space $\Map(\MC_\bullet(U),\MC_\bullet(V))$. The map
commutes with evaluation at the basepoint, with the identity on
$\MC_\bullet(V)$. Taking fibers gives the pointed comparison.
It is natural: pulling back the simplex parameters and substituting
Taylor coefficients commutes with composition.

To obtain the relative comparisons, consider first
$f:U\to T$ and $g:V\to T$. We have
\[
 \mathbf R\underline{\Hom}_{\Li\Alg/T}(U,V)
 \simeq
 \operatorname{hofib}_{f}\!\left(
 \mathbf R\underline{\Hom}_{\Li\Alg}(U,V)
 \xrightarrow{g_*}
 \mathbf R\underline{\Hom}_{\Li\Alg}(U,T)
 \right).
\]
Similarly, for $i:T\to U$ and $j:T\to V$, we have
\[
 \mathbf R\underline{\Hom}_{T/\Li\Alg}(U,V)
 \simeq
 \operatorname{hofib}_{j}\!\left(
 \mathbf R\underline{\Hom}_{\Li\Alg}(U,V)
 \xrightarrow{i^*}
 \mathbf R\underline{\Hom}_{\Li\Alg}(T,V)
 \right).
\]
The analogous formulas hold for pointed spaces.
Applying \eqref{eq:absolute-comparison} to the two maps
inside the homotopy fibers and using naturality proves
both assertions.
\end{proof}

\smallskip 
\begin{theorem}[Quillen realization of connected cyclification]
\label{thm:quillen-cyclification}
Let $G$ be a connected Lie group and $X$ a pointed
connected nilpotent CW space of finite rational type. Let $M$ be a connected
degreewise nilpotent Quillen model of finite type for $X$. Then the
projection $\Cyc^0_{L}(M)\to L$ with $L= L_{BG}$ models the rationalization
of the Borel fibration
\[
 \Map_0(G,X)\longrightarrow\Cyc_G^0(X)\longrightarrow BG .
\]
In particular, there is a pointed weak equivalence over $(BG)_{\QQ}$,
natural in pointed $X$,
\begin{equation}\label{eq:quillen-connected-realization}
 \Cyc_G^0(X)_{\QQ}\ \simeq\
 \MC_\bullet\!\big( 
 \Cyc^0_{L}(M)
   \big).
\end{equation}
\end{theorem}

\begin{proof}
We first show that the spaces $\Cyc_G^0(X_{\QQ})$ and
$BG\times_B^h\MC_\bullet(\Cyc_L^0(M))$,
where $B=\MC_\bullet(L)\simeq(BG)_{\QQ}$,
represent the same functor on the homotopy category
of pointed connected nilpotent spaces of finite rational
type over $BG$. We then apply the Yoneda lemma to identify the representing objects and rationalize the resulting weak equivalence to obtain \eqref{eq:quillen-connected-realization}.

Note that both representing objects are indeed connected nilpotent spaces of finite rational type over $BG$. For the constant component of the $G$-cyclification, this follows from \Cref{prop:cyc-nilpotent}. The homotopy pullback is
connected since $B$ is simply connected, nilpotent by
\cite[Proposition~6.2.5(i)]{MP12}, and of finite rational
type by the homotopy exact sequence of the homotopy
pullback.


Let $Y\to BG$ be any pointed connected nilpotent space of finite rational type, modeled by an $\Li$-morphism $f \colon K\to L$. We claim the following sequence of weak equivalences of the derived mapping spaces:
\[
\begin{aligned}
\mathbf R\Map_{\mathrm{Top}_*/BG}
\big(Y,\Cyc_G^0(X_{\mathbb Q})\big) \;\;
&\simeq \;\;
\mathbf R\Map_{G/\mathrm{Top}_*}
\big(\Tot_{BG}(Y),X_{\mathbb Q}\big)\\
&\simeq \;\;
\mathbf R\Map_{G_{\mathbb Q}/\mathrm{Top}_*}
\big(\Tot_{BG}(Y)_{\mathbb Q},X_{\mathbb Q}\big)\\
&\simeq \;\;
\mathbf R\underline{\Hom}_{\susp L/L_\infty\mathrm{Alg}}
\big(\Tot_L(K),M\big)\\
&\simeq \;\;
\mathbf R\underline{\Hom}_{L_\infty\mathrm{Alg}/L}
\big(K,\Cyc_L^0(M)\big)\\
&\simeq \;\;
\mathbf R\Map_{\mathrm{Top}_*/B}
\big(Y_{\mathbb Q},\MC_\bullet(\Cyc_L^0(M))\big)\\
&\simeq \;\;
\mathbf R\Map_{\mathrm{Top}_*/B}
\big(Y,\MC_\bullet(\Cyc_L^0(M))\big)\\
&\simeq \;\;
\mathbf R\Map_{\mathrm{Top}_*/BG}
\Big(Y,BG\times_B^h\MC_\bullet\big(\Cyc_L^0(M)\big)\Big).
\end{aligned}
\]
The justifications, in order, are
\begin{enumerate}[\bf (i)]
\itemsep=-1pt
    \item
The pointed topological adjunction of \Cref{prop:top-component-correspondence};

\item
Since $X_{\QQ}$ is $\QQ$-local,
rationalizing $G$ and $\Tot_{BG}(Y)$ induces, by the universal property
of rationalization,  weak
equivalences of both the source and the target of the
restriction map
$ \mathbf R\Map_*(\Tot_{BG}(Y), \linebreak[0] X_{\QQ})
\linebreak[1] \longrightarrow
 \mathbf R\Map_*(G,X_{\QQ})
$
and hence of its homotopy fiber at the constant map,
which computes the derived mapping space under $G$
as in the proof of
\Cref{prop:top-component-correspondence};

\item
\Cref{thm:quillen-totalization} and \Cref{lem:quillen-relative-nerve}(ii);

\item
\Cref{cor:relative-derived-representability};

\item
\Cref{lem:quillen-relative-nerve}(i);

\item
The universal property of rationalization, since both $B$ and $\MC_\bullet(\Cyc_L^0(M))$ are rational;

\item The derived base-change adjunction along the rationalization $r:BG\to B$.
\end{enumerate}
All these equivalences are natural in $Y\to BG$.

Taking $\pi_0$ and applying the Yoneda lemma in the homotopy category of pointed connected nilpotent spaces of finite rational type over $BG$ gives the weak equivalence of pointed spaces over $BG$:
\[
\Cyc_G^0(X_{\QQ})
\simeq
BG\times_B^h \MC_\bullet(\Cyc_L^0(M)).
\]

The desired result then follows by rationalization. Indeed, by \Cref{prop:cyc-nilpotent}, the map
\[
\Cyc_G^0(X)\longrightarrow\Cyc_G^0(X_{\mathbb Q})
\]
is a rational equivalence. This yields the weak equivalence of rationalizations:
\[
\bigl(\Cyc_G^0(X)\bigr)_{\mathbb Q}
\simeq
\bigl(\Cyc_G^0(X_{\mathbb Q})\bigr)_{\mathbb Q}.
\]

On the other hand, by \cite[Proposition~6.2.5(ii),(iv)]{MP12}, which we already invoked in the proof of \Cref{thm:quillen-totalization}, rationalization commutes with the connected homotopy pullback in question. Consequently,
\[
\begin{aligned}
\Bigl(BG\times_B^h
  \MC_\bullet\bigl(\Cyc_L^0(M)\bigr)\Bigr)_{\mathbb Q} \;\;
&\simeq \;\;
B\times_B^h\MC_\bullet\bigl(\Cyc_L^0(M)\bigr)\\
&\simeq \;\;
\MC_\bullet\bigl(\Cyc_L^0(M)\bigr).
\end{aligned}
\]
This proves the theorem.
\end{proof}

\subsection{The unrestricted adjunction in the enhanced category}
\label{sssec:enhanced-adjunction}

This unrestricted algebraic statement is independent of the connected realization theorem above. The fiber restriction in \Cref{MainAlgebraicThm} can be removed by
allowing a Maurer--Cartan constant term in an $L_\infty$-morphism.
We use the enhancement of Dolgushev--Rogers \cite[\S 3]{DRenhanced},
translated to our homological grading. Its objects are complete filtered
$L_\infty$-algebras $A=F^1A\supset F^2A\supset\cdots$, with
$A\cong\varprojlim A/F^pA$ and brackets respecting the sum of the
filtration indices. Write $\Li\Alg^{\MC}$ for this
category. A morphism from $A$ to $B$ is a pair
\[
 (\beta,F),\qquad \beta\in\MC(B)\subset B_{-1},\qquad
 F\colon A\to B^\beta,
\]
where the $\Li$-morphism $F$ has zero constant term and is continuous for the induced
filtrations on Chevalley--Eilenberg coalgebras. Thus its Taylor
coefficients, together with $F_0=\beta$, describe an enhanced morphism.
Note that continuity here does not require preservation of each filtration level.

Let $\widehat C(A)$ denote the completion for the filtration induced
from $A$, with coproduct taking values in a completed tensor product.
If $\bar\beta\in B[-1]_0$ corresponds to $\beta$, the pair above is
encoded by the continuous counital dg-coalgebra map
\[
 \widehat F_{\mathrm{enh}}
 =e^{\bar\beta}\widehat C(F)\;\colon\; 
 \widehat C(A)\longrightarrow\widehat C(B),
 \qquad \widehat F_{\mathrm{enh}}(1)=e^{\bar\beta}.
\]
Composition is that of these maps. The filtration makes the
exponentials and substitutions converge. In contrast, an ordinary
conilpotent coalgebra over $\QQ$ has only its distinguished group-like
element, so merely dropping the coaugmentation condition there would
not enlarge the category.

For a concrete setting closed under our constructions, suppose in this
subsection that $L$ is finite-dimensional, abelian, and concentrated in
positive odd degrees. Then $C=C(\susp L)=S(L)$ is finite-dimensional.
Give $L$ the discrete filtration, $\iHom_{\ZZ\Vect}(C,M)$ the
finite-product topology, and $\Cyc_L(M)=L\ltimes \iHom_{\ZZ\Vect}(C,M)$ the product
topology. These topologies admit compatible complete filtrations.
Explicitly, if $d=\dim L$, put
\[
 F^p\iHom_{\ZZ\Vect}(C,M)=\left\{z\ \middle|\
 z(S^rL)\subset F^{\lceil(p+r)/(d+1)\rceil}M
 \text{ for }0\leq r\leq d\right\},
\]
and place $L$ in filtration degree one. Convolution brackets respect
this filtration, and $\iota_y$ raises it by one. For $\Tot_L(K)$,
we use the product topology on $K\oplus \susp L$: continuity of the
corestriction of $f\colon K\to L$ makes it vanish above
some filtration bound $N$, and placing the central summand $\susp L$ in
filtration degree $N$ gives a compatible complete filtration.
Note that different such bounds give the same topology.

\begin{prop}[Enhanced totalization--cyclification adjunction]
\label{prop:enhanced-adjunction}
With these conventions, there is an adjunction
\[
\begin{tikzcd}
 \Tot_L\;\colon\;\Li\Alg^{\MC}/L
\arrow[r,shift left=.5ex]
&
 \Li\Alg^{\MC}\;:\;\Cyc_L,
 \arrow[l,shift left=.5ex]
 \end{tikzcd}
\]
or equivalently a natural bijection
\begin{equation}\label{eq:enhanced-adjunction}
 \Hom_{\Li\Alg^{\MC}}\big(\Tot_L(K),M\big)
 \cong
 \Hom_{\Li\Alg^{\MC}/L}\big(K,\Cyc_L(M)\big).
\end{equation}
(No fiber map is prescribed on the left, and no connected truncation is
taken on the right.)
\end{prop}

\begin{proof}
Since $L_{-1}=0$, every enhanced structure morphism to $L$ has zero
constant term. The totalization is therefore defined by the same
pullback as before, now completed, and
\[
 \widehat C(\Tot_L(K))\cong\widehat C(K)\,\widehat\otimes\, C\,.
\]
Let $\varphi\colon\widehat C(K)\widehat\otimes C\to M[-1]$ be the
corestriction of an enhanced morphism $\Phi$. Using the suspension
identifications of the proof of \Cref{MainAlgebraicThm}, set
\[
 \widetilde\varphi(x)(a)=\varphi(x\otimes a),\qquad
 \psi=f_{\mathrm{core}}+\widetilde\varphi.
\]
Finite-dimensionality of $C$ makes currying and uncurrying continuous.
The differential calculation in that proof, now including the
arity-zero terms, identifies enhanced morphisms $\Phi$ with enhanced
morphisms $\Psi$ over $L$. In particular, if
$\bar\tau=\widetilde\varphi(1)$, that calculation gives
$\tau\in\MC(\iHom_{\ZZ\Vect}(C,M))$ and
\[
 \psi(1)=(0,\bar\tau),\qquad
 \widehat\Psi_{\mathrm{enh}}(1)=e^{(0,\bar\tau)}.
\]
Its pointed part has target $(\Cyc_L(M))^{(0,\tau)}$.
This constant term is allowed in the enhanced category. Conversely,
uncurrying an enhanced morphism over $L$ gives $\Phi$ by the same
calculation. The constructions are inverse and natural: totalization
acts by pullback, and cyclification acts by convolution postcomposition.
This proves the adjunction.
\end{proof}

The element $\tau$ records the entire enhanced restriction of $\Phi$
to $\susp L$. Its value at $1\in C$ is the constant term $\Phi_0$.
Thus $\Phi_0=0$ only forces $\tau(1)=0$, whereas $\Psi_0=0$ forces
$\tau=0$, equivalently $\Phi i_K=0$.
This explains the coslice condition in the ordinary correspondence:
fixing the fiber map to zero selects the coaugmentation-preserving
curried morphisms, and connected sources then give the factorization
through $\Cyc_L^0(M)$ used in \Cref{MainAlgebraicThm}.

\section{Sullivan models from the Quillen realization theorems}
\label{sec:Sullivan}\label{sec:direct-Quillen-Sullivan}
\subsection{The relative Sullivan model of totalization}
\label{sec:top-totalization-model}
Write $W=\bigoplus_i\QQ u_i$, $|u_i|=d_i+1$, with $d_i$ odd. Dualizing
the abelian models $L$ and $\susp L$ of \cref{sec:quillen-totalization} gives
\begin{equation}\label{eq:intro-lie-sullivan-models}
 A=C^\bullet_{\mathrm{CE}}(L)=S(W),\qquad
 B=C^\bullet_{\mathrm{CE}}(\susp L)=\Lambda(t_1,\ldots,t_r),\qquad |t_i|=d_i ,
\end{equation}
both with zero differential. Thus $(A,0)$ is the minimal Sullivan model of $BG$,
freely generated by the universal rational
characteristic classes $u_i$. We choose the primitive
generators $t_i$ of $H^*(G;\QQ)$ so that they
transgress to the corresponding $u_i$ in the
universal principal $G$-bundle. The dual of $\susp L\to E_L\to L$ is then
\begin{equation}\label{acyclicclosure0}
 A\longrightarrow (A\otimes B,D)\longrightarrow B,
 \qquad Du_i=0,\quad Dt_i=u_i .
\end{equation}
Here and below $C^\bullet_{\mathrm{CE}}$ denotes degreewise dual cochains
on the coaugmented chain coalgebra.

\begin{cor}[Sullivan model of the total space and its fiber]
\label[corollary]{prop:top-totalization-model}
Suppose $g:Y\to BG$ satisfies the hypotheses of
Theorem~$\ref{thm:quillen-totalization}$, and let $\rho:A\to N$ be
an augmented Sullivan model of $g$. The following diagram models
$G\to \Tot_{BG}(Y)\to Y$ contravariantly:
\begin{equation}\label{eq:top-totalization-algebra}
 N\xrightarrow{\qquad}\; \Tot_A(N):=N\otimes_A(A\otimes B,D)
       =(N\otimes B,D)\;\xrightarrow{\;\;q_N\;\;} B .
\end{equation}
Here $D|_N=d_N$, $Dt_i=\rho(u_i)$, and
$q_N(n\otimes b)=\varepsilon_N(n)b$.
In particular, the cocycles $\rho(u_i)$ represent
the characteristic classes $g^*u_i$ of the principal
$G$-bundle $\Tot_{BG}(Y)\to Y$.
\end{cor}
\begin{proof}
For $N=C^\bullet_{\mathrm{CE}}(K)$ and $\rho=C^\bullet_{\mathrm{CE}}(f)$,
dualize the coalgebra pullback defining $\Tot_L(K)$. Its underlying
graded coalgebra is $C(K)\otimes C(\susp L)$, so its dual is $N\otimes B$;
$C(\susp L)$ is finite, and the connected chain coalgebras are degreewise
finite. Pullback of the twisting coderivation gives
$Dt_i=\rho(u_i)$, including the decomposable terms of $\rho(u_i)$
if $f$ is not strict. The coalgebra inclusion $b\mapsto1\otimes b$
dually gives $q_N$. Theorem~\ref{thm:quillen-totalization} identifies
this entire diagram. Changing $N$ to another model under $A$ preserves
the diagram up to quasi-isomorphism: adjoining the $t_i$ is a relative
Sullivan extension, and filtration by exterior length shows directly that
a quasi-isomorphism of inputs induces one on the extensions.
\end{proof}

For example, take the bundle classified by the maximal torus inclusion
$S^1\hookrightarrow \SU(2)$. Its total space over $BS^1$ is homotopy
equivalent to $\SU(2)/S^1=S^2$. If $x=c_1$ is the degree-two class on
$BS^1$, the two weights $1,-1$ give $\rho(c_2)=-x^2$. Thus its model
is $(\QQ[x]\otimes\Lambda(t_3),Dt_3=-x^2)$. On the minimal Quillen
models, the linear part of the classifying map vanishes by degree;
its quadratic Taylor term gives the nonzero binary bracket in the
model of $S^2$. (Keeping only the linear cone in this example would
incorrectly give an abelian model.)

\subsection{The connected Sullivan cyclification algebra}
\label{sec:sullivan-coefficients}
Let $(S(V),d)$ be a connected minimal Sullivan algebra of finite type.
For each ordered subset $I=\{i_1<\cdots<i_k\}$ and each generator $v$,
form a coefficient $v_I$ of degree $|v|-\sum_{i\in I}d_i$, with
$v_\varnothing=v$. Write $s_i$ for exterior multiplication by the
$i$th index on these generators, extended as an odd derivation of
degree $-d_i$ and zero on $A$. Thus $v_I=s_{i_1}\cdots s_{i_k}v$,
$s_i^2=0$ and $s_is_j=-s_js_i$.

\begin{defn}[Sullivan cyclification]
\label[definition]{alg-cyc2}
The full coefficient algebra $\Cyc_W(S(V),d)$ is free as a graded
commutative algebra under $A$ on all the $v_I$, with differential
defined recursively by
\begin{equation}\label{eq:sullivan-cyc-differential}
  Du_i=0,\qquad Dv=dv+\sum_i u_i s_i v,\qquad D s_i=-s_iD.
\end{equation}
The connected algebra $\Cyc_W^0(S(V),d)$ is the differential quotient
at the constant map: kill negative-degree coefficients and set
degree-zero coefficients equal to zero.
\end{defn}
Indeed, $D^2=0$: the derivation extending $d$ by anticommuting with
the $s_i$ squares to zero, and it anticommutes with $\sum u_i s_i$,
whose square is also zero. For minimal input the ordinary graded
ideal of the nonpositive coefficients is already a differential ideal.
Every inherited term in $D(v_I)$ is decomposable, and a mixed term
is $\pm u_jv_{I\cup\{j\}}$. If $|v_I|\leq0$, such a mixed
coefficient has negative degree; a decomposable inherited term of
degree at most one cannot be a product only of positive coefficients.
Consequently
\begin{equation}\label{vanish}
  \Cyc_W^0(S(V),d)=(A\otimes S(V_+),D),\qquad
  V_+=\langle v_I:\ |v|-\textstyle\sum_{i\in I}d_i>0\rangle .
\end{equation}
In formulas in the connected algebra an $s_i$ giving a nonpositive
coefficient is understood to give zero.

\subsection{Generators and signs in Chevalley--Eilenberg cochains}

Let $W=\bigoplus_{i=1}^r\mathbb Q u_i$, where $|u_i|=e_i$ is positive
and even, and put $\delta_i=e_i-1$. Let
$L=\bigoplus_i\mathbb Q E_i$ be abelian, with $|E_i|=\delta_i$ and
$C^\bullet_{\mathrm{CE}}(L)=(S(W),0)$. We write the chain coalgebra of $\susp L$ in its concrete form
\begin{equation}\label{eq:qs-exterior-C}
 C:=C(\susp L)=\QQ[E_1,\ldots,E_r],\qquad
 \Delta(E_i)=E_i\otimes1+1\otimes E_i.
\end{equation}
Here $\QQ[E_1,\ldots,E_r]$ is the free graded-commutative algebra
with the indicated coproduct. Since the $E_i$ are odd, they
anticommute and square to zero, so $C$ has dimension $2^r$.
For $I=\{i_1<\cdots<i_k\}$ write
$E_I=E_{i_1}\cdots E_{i_k}$ and
$\delta_I=\sum_{i\in I}\delta_i$.

Let $(S(V),d)$ be a connected finite-type minimal Sullivan algebra
with a Sullivan ordering, and let $M$ be its minimal homological
$L_\infty$-model. Thus $C^\bullet_{\mathrm{CE}}(M)\cong(S(V),d)$ and,
on compatible homogeneous bases, $v\in V^n$ corresponds to
$m_v\in M_{n-1}$. Then
\begin{equation}\label{eq:qs-H}
 \Cyc^0_L(M)=L\ltimes\iHom_{\ZZ\Vect}(C,M)_{\ge0}.
\end{equation}
The operations on $\iHom(C,M)$ convolve the coproduct of $C$ with the brackets
of $M$. The mixed action will be specified below.

Let $f_{I,v}\in\iHom(C,M)$ send $E_I$ to $m_v$ and every other exterior basis
element to zero. Then
\begin{equation}\label{eq:qs-degree-dictionary}
 |f_{I,v}|=|v|-1-\delta_I,\qquad
 \left|\,\text{CE cochain dual to }f_{I,v}\,\right|=|v|-\delta_I.
\end{equation}
Thus $f_{I,v}\in \iHom(C,M)_{\ge0}$ exactly when $|v|-\delta_I>0$.
Denote its CE dual by $v_I=s_{i_1}\cdots s_{i_k}v$, with
$v_\varnothing=v$. We use ordered exterior evaluation
$\langle E_I,t_J\rangle=\delta_{IJ}$ and the unnormalized symmetric
CE pairing. The evaluation identity
\eqref{eq:qs-exp-evaluation-precise} below
fixes the suspension signs. In these conventions, primitive
multiplication transposes to the odd derivation $s_j$:
\begin{equation}\label{eq:qs-s-ordered}
 s_j(v_I)=
 \begin{cases}
 (-1)^{\#\{i\in I:i<j\}}v_{I\cup\{j\}}, & j\notin I,\ \ |v_{I\cup\{j\}}|>0,
 \\
 \; 0, &\text{otherwise}.
 \end{cases}
\end{equation}
In particular, $s_is_j=-s_js_i$ and $s_i^2=0$.

To identify the Chevalley–Eilenberg differential with the Sullivan cyclification differential, we first record the sign and multiplicity conventions relating the exterior coproduct to the contraction operators $s_i$.

\begin{lemma}[Exterior evaluation and symmetric multiplicities]
\label{lem:qs-koszul-partition}
Order the indices $1<\cdots<r$, write
$s_I=s_{i_1}\cdots s_{i_k}$ and $t_I=t_{i_1}\cdots t_{i_k}$
for $I=\{i_1<\cdots<i_k\}$, and put $s_\varnothing=\mathrm{id}$.

\vspace{-3mm} 
\begin{enumerate}[\bf (i)]
\itemsep=-2pt
    \item 
With odd exterior parameters $t_i$ of degree $\delta_i$ and
$\Theta=\sum_i t_i s_i$, evaluation in the graded tensor product
satisfies
\begin{equation}\label{eq:qs-exp-evaluation-precise}
 e^{-\Theta}z
 =\sum_I(-1)^{|I|(|I|+1)/2}\,t_I s_Iz.
\end{equation}
The identity $e^{-\Theta}(z_1\cdots z_m)
=\prod_a e^{-\Theta}(z_a)$ gives the ordered graded Leibniz
rule: its terms are dual, with all Koszul signs, to the iterated
coproduct of $C$ in \eqref{eq:qs-exterior-C} under
$\langle E_I,t_J\rangle=\delta_{IJ}$. Coefficients containing
nonpositive-degree generators vanish in the connected quotient.

\item For the CE transpose, if $a_j$ are suspended coalgebra inputs,
use the unnormalized symmetric pairing
\begin{equation}\label{eq:qs-unnormalized-symmetric-pairing}
 \langle z_1\cdots z_m,a_1\odot\cdots\odot a_m\rangle
 =\sum_{\sigma\in\mathfrak S_m}
    \epsilon_{\mathrm{Kos}}(\sigma;z,a)
    \prod_{a=1}^m\langle z_a,a_{\sigma(a)}\rangle,
\end{equation}
where $\epsilon_{\mathrm{Kos}}$ is the graded tensor-product
permutation sign. In particular, $m$ identical even cochain
generators yield the coefficient $m!$.
\end{enumerate}
\end{lemma}
\begin{proof}
The degree-zero operator $\Theta$ is a derivation. To obtain
\eqref{eq:qs-exp-evaluation-precise}, expand its exponential:
the $k!$ orders of each subset cancel the exponential denominator,
and moving the odd $s_i$ past the odd $t_j$ gives the displayed
factor $(-1)^{k(k+1)/2}$. Since $e^{-\Theta}$ preserves products,
coefficient extraction gives the graded Leibniz rule, including
the signs from moving $t_i$ past coefficient factors.

Multiplication of the $t_i$ is dual to the coproduct of $C$;
therefore the same coefficient extraction supplies every convolution
term. Finally, \eqref{eq:qs-unnormalized-symmetric-pairing} is the
symmetric-algebra/symmetric-coalgebra pairing: it sums the $m!$
graded bijections of input factors. Equal even inputs add, while
odd inputs carry the Koszul cancellations. This verifies both
the signs and multiplicities used in the comparison.
\end{proof}

\subsubsection{The strict action on the convolution algebra}

For $E\in L$, left multiplication $\mu_E:C\to C$ is a graded
coderivation because $E$ is primitive:
\begin{equation}\label{eq:qs-mu-coderivation}
 \Delta\mu_E=(\mu_E\otimes\mathrm{id}
                  +\mathrm{id}\otimes\mu_E)\Delta.
\end{equation}
The tensor product of maps has its graded sign, and
$\mu_{E_i}\mu_{E_j}=-\mu_{E_j}\mu_{E_i}$.
Graded precomposition gives the convolution action
\begin{equation}\label{eq:qs-iota}
 \iota_E(f)=(-1)^{|E||f|}f\circ\mu_E.
\end{equation}
It has degree $|E|$. By \eqref{eq:qs-mu-coderivation} it is an
$L_\infty$ derivation: writing $Q_{\mathrm{conv}}$ for the convolution
codifferential and $\widehat\iota_E$ for the induced coderivation,
\begin{equation}\label{eq:qs-commutator-identity}
 [Q_{\mathrm{conv}},\widehat\iota_E]=0.
\end{equation}
The commutator is graded; the suspension signs are those of
\eqref{eq:qs-exp-evaluation-precise}.

\begin{prop}[Quillen semidirect compatibility]
\label{prop:qs-semidir}
Under these conventions, the brackets
\begin{equation}\label{eq:qs-semidir-brackets}
 \ell_m^{\mathrm{cyc}}|_{\iHom(C,M)^{\otimes m}}=\ell_m^{\mathrm{conv}},\qquad
 \ell_2^{\mathrm{cyc}}(E,f)=\iota_E(f),
\end{equation}
together with graded skewsymmetry and zero brackets for two or more
$L$-inputs or higher mixed arities, define a minimal homological
$L_\infty$-structure on
$\Cyc^0_L(M)$.
\end{prop}
\begin{proof}
Coassociativity of $\Delta$ and the $L_\infty$ identities of $M$
give $Q_{\mathrm{conv}}^2=0$. Equation~\eqref{eq:qs-commutator-identity} gives
the identities with one $L$-input, and
$\mu_{E_i}\mu_{E_j}=-\mu_{E_j}\mu_{E_i}$ gives those with two.
These are the components of $Q_{\mathrm{cyc}}^2=0$.
Minimality of $M$ and the zero differential on $C$ make the unary
bracket vanish. Convolution respects $\iHom(C,M)_{\ge0}$, and the mixed
bracket raises degree because $|E_i|>0$.
\end{proof}

\subsection{The Quillen--Sullivan comparison theorem}
\label{sec:comparison}

It remains to identify the cochain differential. We do this on generators
so that the comparison gives an isomorphism under the specified base,
with signs fixed for the calculations below.


\begin{theorem}[Direct algebraic Quillen--Sullivan comparison for cyclification]
\label{thm:qs-CE-isomorphism}
Under the hypotheses above, there is an isomorphism of connected
DGCAs under $(S(W),0)$,
\begin{equation}\label{eq:qs-main-isomorphism}
 C^\bullet_{\mathrm{CE}}\Bigl(L\ltimes
         \iHom_{\ZZ\Vect}(C,M)_{\ge0}\Bigr)
 \;\cong\;
 \operatorname{Cyc}^0_W\bigl(S(V),d\bigr).
\end{equation}
Here the right-hand side is the connected Sullivan cyclification of
Definition~$\ref{alg-cyc2}$, with its positive-degree generator quotient,
and the isomorphism sends the CE cochains dual to $E_i$ and $f_{I,v}$
to $u_i$ and $v_I$, respectively. Under this identification, its
differential is
\begin{equation}\label{eq:qs-D-recurrence}
 D u_i=0,\qquad
 Dv=dv+\sum_i u_i s_iv,\qquad
 D(s_iv)=-s_i(Dv).
\end{equation}
\end{theorem}

\begin{remark}[Why the coefficient differentials agree]
The exterior coproduct on $C$ is dual to multiplication in
$\Lambda(t_1,\ldots,t_r)$, so its convolution terms transpose to
the graded Leibniz terms of the odd contractions $s_i$.
Primitive multiplication transposes to the $s_i$ action, supplying
the $u_i s_i$ term. The ordered evaluation and unnormalized
symmetric pairings fix the signs and multiplicities; see
Lemma~\ref{lem:qs-koszul-partition}.
\end{remark}

\begin{proof}[Proof of Theorem~$\ref{thm:qs-CE-isomorphism}$]
\emph{Underlying graded algebra.}
By \eqref{eq:qs-degree-dictionary}, the positive-degree CE cochain
generators are precisely the $u_i$ and $v_I$ with
$|v_I|=|v|-\delta_I>0$. Thus the two underlying graded-commutative
algebras are canonically identified after the choice of compatible
suspension pairings. The finite dimensionality of $C$ and the
degreewise finite type of $V$ ensure that every cohomological
degree of the connected model is finite-dimensional; hence the
graded dual of the cofree CE chain coalgebra gives the ordinary
positive-degree free graded-commutative algebra. The full untruncated
algebra instead requires care with completed symmetric algebras.

\emph{Higher operations inherited from the target $\left(S(V),d\right)$.}
The convolution brackets use the iterated coproduct of $C$.
After transposing, its ordered partitions are exactly the
graded Leibniz terms obtained by applying the contractions
$s_i$ to the target differential. The evaluation pairing
\eqref{eq:qs-exp-evaluation-precise} fixes the Koszul signs,
while the unnormalized symmetric pairing
\eqref{eq:qs-unnormalized-symmetric-pairing} accounts for
repeated inputs. The mapping-space differential is determined by
$D_{\mathrm{map}}v=dv$ and
\[
  D_{\mathrm{map}}(s_iw)=-s_i(D_{\mathrm{map}}w)
\]
for every mapping-space generator $w$. The ordered-partition
verification is in Lemma~\ref{lem:qs-koszul-partition}.

\emph{Mixed binary operations.}
For a homogeneous basis map $f_{J,v}$ supported on $E_J$,
primitive multiplication satisfies
$\mu_{E_j}(E_I)=0$ for $j\in I$, and otherwise
$\mu_{E_j}(E_I)=(-1)^{\#\{i\in I:i<j\}}E_{I\cup\{j\}}$.
The convolution action is the graded precomposition
$\iota_{E_j}f=(-1)^{|E_j||f|}f\circ\mu_{E_j}$;
under the ordered evaluation pairing
\eqref{eq:qs-exp-evaluation-precise} its transpose is $s_j$.
Consequently, the mixed contribution to the differential
is $\sum_j u_j s_j$.
Since the odd contractions anticommute and $s_i(u_j)=0$,
we have
\[
  \Bigl(\sum_j u_j s_j\Bigr)s_i
  =-s_i\Bigl(\sum_j u_j s_j\Bigr).
\]
The inherited and mixed terms therefore give
$Dv=dv+\sum_j u_js_jv$ and
$D(s_iw)=-s_i(Dw)$, as asserted in
\eqref{eq:qs-D-recurrence}.
There are no other brackets: the $L$-part is abelian and no higher
mixed brackets have been introduced. Hence no further terms can
appear in the CE differential. The identification is consequently
an isomorphism of DGCAs, not merely of graded algebras.
\end{proof}

\subsection{The Sullivan minimal model of cyclification}

\begin{cor}[Sullivan realization of connected cyclification]
\label[corollary]{thm:top-model-derived-new}
Under the hypotheses of Theorem~$\ref{thm:quillen-cyclification}$, let
$(S(V),d)$ be the minimal Sullivan model of $X$. Then the inclusion
\[
 \big(S(W),0\big)\longrightarrow \Cyc_W^0\big(S(V),d\big)
\]
is a relative Sullivan model of $\Cyc_G^0(X)\to BG$, and its target
is a minimal Sullivan model of $\Cyc_G^0(X)$. Its fiber model is
obtained by setting all $u_i=0$.
\end{cor}
\begin{proof}
Choose the minimal $L_\infty$-model $M$ dual to $(S(V),d)$.
Theorem~\ref{thm:quillen-cyclification} identifies the projection
$\Cyc_L^0(M)\to L$ with the rationalized Borel projection. Applying
Chevalley--Eilenberg cochains gives a model under $S(W)$
\cite[Theorem~2.3 and Proposition~6.1]{Berglund11}.
Theorem~\ref{thm:qs-CE-isomorphism} identifies those cochains,
including the base inclusion, with \eqref{vanish}.

To see minimality explicitly, put the $u_i$ first, then order the
$v_I$ by a Sullivan ordering of $v$ and, for fixed $v$, by decreasing
cardinality of $I$. Inherited terms involve only contractions of
earlier generators, while each mixed term uses $u_j$ and a coefficient
with a larger index set. Thus we have a Sullivan ordering. The
inherited terms are decomposable by minimality of $d$ and the
mixed terms are decomposable by \eqref{vanish}. This proves both
relative cofibrancy and absolute minimality. Tensoring this relative
model with $\QQ$ over $S(W)$ gives the fiber.
\end{proof}

\section{Applications and examples}
\label{sec:examples}
\subsection{Computing the effect of source translation}
\label{subsec:examples-borel-mechanism}\label{subsec:example-rule}
Write $d_i$ for the odd primitive degrees of $G$ and $|u_i|=d_i+1$.
The base and fiber of the projection
\begin{equation}\label{eq:ex-borel-fibration}
 \Map_0(G,X)\longrightarrow EG\times_G\Map_0(G,X)\longrightarrow BG
\end{equation}
can be read from a single differential. For the mapping-space fiber,
take the positive coefficients $v_I$ and the differential determined
by $D_{\mathrm{map}}v=dv$ and $D_{\mathrm{map}}s_i=-s_iD_{\mathrm{map}}$.
For the homotopy quotient, adjoin the base classes and use
\begin{equation}\label{eq:ex-map-vs-borel}
 D_{\mathrm{cyc}}=D_{\mathrm{map}}+\sum_i u_i s_i,
 \qquad |s_i|=-d_i,\qquad |u_i|=d_i+1 .
\end{equation}
On the Quillen side the second summand is dual to the mixed brackets
induced by primitive multiplication. Below, $\Cyc^0_{W_G}(M(X))$
denotes the Sullivan algebra and $\Cyc_G^0(X)$ the constant component of the $G$-cyclification space.

\begin{prop}[Degree cutoff]
\label{prop:examples-degree-cutoff}
If the generators of $M(X)$ have degree at most $N$ and $d_j\geq N$,
the variable $u_j$ occurs in no differential. In particular, if $W'$
is spanned by the other base classes, then
\[
 \Cyc_W^0(M(X))\cong\Cyc_{W'}^0(M(X))\otimes(\QQ[u_j],0).
\]
\end{prop}
\begin{proof}
Every $s_jv_I$ has degree at most $N-d_j\leq0$ and so is zero in
\eqref{vanish}. This removes all occurrences of $u_j$ from
\eqref{eq:ex-map-vs-borel}.
\end{proof}

\subsection{Lie groups}
\label{sec:lie}

For simple compact groups, the primitive degrees are given in the following table (see \cite{FHT,Chev,MT91}):
\begin{center}
\small
\begin{tabular}{@{}ll@{}}
\rowcolor{lightgray} \bf Type or group & \bf Degrees $d_i$ of primitive generators in $H^*(G;\mathbb Q)$ \\
\hline 
$A_n={\SU}(n+1)$ & $3,5,\ldots,2n+1$ \\
\rowcolor{lightgray} $B_n={\rm Spin}(2n+1)$ & $3,7,\ldots,4n-1$ \\
$C_n={\rm Sp}(n)$ & $3,7,\ldots,4n-1$ \\
\rowcolor{lightgray} $D_n={\rm Spin}(2n)$ & $3,7,\ldots,4n-5,\,2n-1$ \\
$G_2$ & $3,11$ \\
\rowcolor{lightgray} $F_4$ & $3,11,15,23$ \\
$E_6$ & $3,9,11,15,17,23$ \\
\rowcolor{lightgray} $E_7$ & $3,11,15,19,23,27,35$ \\
$E_8$ & $3,15,23,27,35,39,47,59$ 
\end{tabular}
\end{center}
For $\SO(m)$, the same list holds rationally as for its double cover
$\Spin(m)$; torus factors add degree-one primitives and degree-two
classifying-space generators.  The generator degrees can be read from
the exponents of the Weyl group.  Formula
\eqref{eq:intro-lie-sullivan-models}, rather than the list itself,
provides all the data needed for the cyclification construction: one
contraction of degree $-d_i$ and one base class of degree $d_i+1$ for
each primitive.

\smallskip\noindent\emph{Notation for explicit comparisons.}
In the applications below, write
\[
 \mathfrak Q_{G,X}:=L_{BG}\ltimes
      \iHom_{\ZZ\Vect}(C_G,M_X)_{\ge0},
\]
where $L_{BG}$ models the rational classifying-space directions,
$C_G$ is the exterior coalgebra of $G$, and $M_X$ is the Quillen
model of the target.  The two sides of
\eqref{eq:qs-main-isomorphism} will be displayed \emph{separately}:
$C^\bullet_{\mathrm{CE}}(\mathfrak Q_{G,X})$ on the Quillen side and
$\Cyc^0_{W_G}(M(X))$ on the Sullivan side.  We write their
differentials as $D_{\mathrm{CE}}$ and $D_{\mathrm{Sul}}$ until
we check that the identity on the displayed cochain generators
intertwines them.  
All Taylor coefficients below use the suspended, unnormalized
symmetric pairing of Lemma~\ref{lem:qs-koszul-partition}.

\medskip 
Theorem~\ref{thm:qs-CE-isomorphism} compares the \emph{constant}
component after the positive-degree quotient. We display that
isomorphism explicitly, then distinguish the componentwise models
selected by genuine target actions. Write
$\mathfrak Q^{(\lambda)}_{G,X}$ for a componentwise Quillen model;
at $\lambda=0$ it equals $\mathfrak Q_{G,X}$, while for
$\lambda\ne0$ it is not the minimal semidirect product appearing
in the theorem.

\begin{example}[\bf $\SU(2)$-cyclification of $S^3$]
\label{ex-SU2-S3-components}
Here we encounter a contracted generator of \emph{degree zero}.  It also lets us distinguish the
source-translation action defining cyclification from two familiar
\emph{target} actions of $\SU(2)$ on itself. 
The components of the underlying space
$\operatorname{Map}(S^3,S^3)$, before taking the homotopy quotient,
belong to the classical mapping-space problem studied in \cite{Han74}.
Identify the target
$S^3\cong \SU(2)$ and let
\[
 M(S^3)=(\Lambda(z_3),0),\quad
 H^*(\SU(2);\QQ)=\Lambda(t_3),\quad
 M(B\SU(2))=(\QQ[u_4],0).
\]
The contraction $s$ has degree $-3$, so
$c_0=sz_3$ has degree zero.  There are no positive-degree
contracted coefficients.  Before choosing a component, the coefficient
calculation gives the formal parameter algebra below.  This is not
being identified with the cochains of the whole disconnected mapping
space: its degree-zero variable must be specialized componentwise.
\begin{equation}\label{eq:ex-SU2-S3-family}
 \bigl(\QQ[c_0,u_4]\otimes\Lambda(z_3),D\bigr),
 \qquad Dz_3=u_4c_0,\quad Du_4=Dc_0=0.
\end{equation}
The degree-zero coefficient records the map component:
$f_\lambda^*(z_3)= - \lambda t_3$ with
$\lambda\in\QQ$ being the negative of the rational mapping degree. The sign follows from the evaluation convention
\eqref{eq:qs-exp-evaluation-precise}. Specializing $c_0= \lambda$ gives the connected
model for that component,
\begin{equation}\label{eq:ex-SU2-S3-lambda}
 (\mathcal A_{\lambda},D_{\lambda})
 =\bigl(\QQ[u_4]\otimes\Lambda(z_3),D_\lambda\bigr),
 \qquad D_\lambda z_3=\lambda u_4,
 \quad D_\lambda u_4=0.
\end{equation}
Unlike the nonconstant $S^4$ specializations below,
\eqref{eq:ex-SU2-S3-lambda} has a direct topological verification on
rationalized inputs.  The target and source are both rational
abelian $H$-spaces $K(\QQ,3)$.  On the component labeled by
$\lambda$, evaluation at the identity identifies the free mapping
space, up to homotopy, with $K(\QQ,3)$, and source translation sends
\[
 (g,a)\longmapsto a + \lambda g.
\]
Thus for $\lambda=0$ the action is homotopically trivial; for
$\lambda\ne0$ it is, after an automorphism, the free translation
action of $K(\QQ,3)$ on itself.  Consequently,
\begin{equation}\label{eq:ex-SU2-S3-components-topology}
 \Map_{\lambda}
 \big(\SU(2)_{\QQ},S^3_{\QQ}\big)\sslash \SU(2)_{\QQ}
 \simeq
 \begin{cases}
   K(\QQ,3)\times K(\QQ,4),&\lambda=0,\\
   \; \{*\},&\lambda\ne0.
 \end{cases}
\end{equation}
The DGCA computation checks this: at $\lambda=0$ the differential
vanishes and $H^*=\QQ[u_4]\otimes\Lambda(z_3)$; at
$\lambda\ne0$ the pair $z_3,u_4$ is acyclic, so $H^*=\QQ$.

\smallskip\noindent\emph{Quillen model and Sullivan--Quillen comparison.}
Write $U_3,Z_2$ for the homological Quillen generators dual to
$u_4,z_3$, and $\bar U_4,\bar Z_3$ for their suspended
cogenerators.  Since the Sullivan differential
\eqref{eq:ex-SU2-S3-lambda} contains only a linear term, the
entire $L_\infty$ structure is
\begin{equation}\label{eq:ex-SU2-S3-quillen}
 q_1(\bar U_4)=\lambda\bar Z_3,
 \qquad q_1(\bar Z_3)=0,
 \qquad q_m=0\quad(m\ge2).
\end{equation}
In homological notation this is the two-term differential
$\partial U_3=\lambda Z_2$, $\partial Z_2=0$,
with vanishing brackets.  Its CE differential recovers
$D_\lambda z_3=\lambda u_4$ \emph{exactly}; there is no
factorial because $q_1$ has one input.  The $\lambda=0$ Quillen
model is the abelian sum $\QQ U_3\oplus\QQ Z_2$.
For $\lambda\ne0$ the complex is contractible, and its minimal
replacement is the zero $L_\infty$-algebra.
As an independent totalization check, adjoin $t_3$ with
$Dt_3=u_4$; then $\widehat z_3=z_3-t_3c_0$ is closed in the
universal family \eqref{eq:ex-SU2-S3-family}.

\smallskip\noindent\emph{Two genuine target actions.}
Left multiplication $g\cdot x=gx$ on $S^3=\SU(2)$ is free and
transitive, and its target homotopy quotient is
$S^3\sslash \SU(2)\simeq *$.  The equivariant orbit map
\[
 j(x)(h)=h^{-1}x
\]
is of degree $-1$ as a map $h\mapsto h^{-1}x$; it therefore
selects precisely the $\lambda= 1$ component of
\eqref{eq:ex-SU2-S3-components-topology}.  The resulting
comparison $S^3\sslash \SU(2)\to\operatorname{Cyc}_{\SU(2)}(S^3)$
lands in a rationally contractible component, agreeing with its
Sullivan and Quillen models.  By contrast, conjugation
$g\cdot x=gxg^{-1}$ has an orbit map of degree zero (its image
lies in a conjugacy class).  Its homotopy quotient is
$S^3\sslash_{\mathrm{conj}}\SU(2)\simeq LB\SU(2)$, with rational
model $(\QQ[u_4]\otimes\Lambda(z_3),0)$, corresponding to the
\emph{constant-component type}.  These target actions are
additional geometric data; neither is required in order to define
the source-translation cyclification above.

\smallskip 
The CE transpose of \eqref{eq:ex-SU2-S3-quillen} recovers \eqref{eq:ex-SU2-S3-lambda}. The topological comparison of the constant and nonconstant components was established in \eqref{eq:ex-SU2-S3-components-topology}.
\end{example}

\begin{example}[\bf $\SU(2)$ acting on mapping space of $S^7$]
For $\SU(2)\simeq S^3$ one has
$M(B\SU(2))=(\QQ[u_4],0)$; hence $|s|=-3$.
Consider the odd sphere $S^7$, with minimal model
$M(S^7)=(\Lambda(z_7),0)$. The only additional mapping generator is
$a_4=sz_7$. Both $u_4$ and $a_4$ are even, whereas $z_7$ is odd:
\begin{center}
\begin{tabular}{cccc}
\rowcolor{lightgray} \bf  Generator & $u_4$ & $a_4=sz_7$ & $z_7$ \\ \hline
 degree & $4$ & $4$ & $7$ \\
\rowcolor{lightgray} differential & $0$ & $0$ & $u_4a_4$
\end{tabular}
\end{center}
Thus
\begin{equation}\label{eq:ex-SU2-S7}
 \Cyc^0_{W_{\SU(2)}}(M(S^7))
 =\big(\QQ[u_4,a_4]\otimes\Lambda(z_7),D\big),
 \qquad Dz_7=u_4a_4.
\end{equation}
There are no further generators, because $s^2=0$.
The formula is homogeneous ($|u_4a_4|=8=|z_7|+1$), and
$D^2=0$ immediately.

\smallskip\noindent\emph{Cohomology.}
Every element is uniquely $f+z_7g$, where
$f,g\in\QQ[u_4,a_4]$. Its differential is $u_4a_4g$,
up to the ordering of the odd factor. Since $u_4a_4$ is a non-zero-divisor in the polynomial
ring, the only cocycles containing a $z_7$-term are zero.
Consequently
\[
 H^*(\Cyc^0_{W_{\SU(2)}}(M(S^7)))
 \cong\QQ[u_4,a_4]/(u_4a_4),\qquad
 P(t)=\frac{1+t^4}{1-t^4}.
\]
There are precisely two independent cohomology classes in each
positive degree divisible by four, represented by $u_4^k$ and
$a_4^k$.

\smallskip\noindent\emph{Quillen interpretation.}
The shifted dual gives a minimal homological Lie algebra generated by
$U_3,A_3,Z_6$. Its only essential bracket is
$[U_3,A_3]\sim Z_6$ (up to the chosen Chevalley--Eilenberg
normalization). It corresponds to the rational Whitehead product of
the two degree-four homotopy classes, valued in degree seven.
By contrast the free mapping space has, rationally,
$\operatorname{Map}(S^3,S^7)\simeq_\QQ K(\QQ,7)\times K(\QQ,4)$;
the differential $Dz_7=u_4a_4$ arises only after algebraic
$\SU(2)$-cyclification.

\smallskip\noindent\emph{A complete Quillen model and its CE dual.}
The Sullivan generators are $u_4,a_4,z_7$, so the desuspended
Quillen generators are
$U_3,A_3,Z_6$.  Write $\bar U,\bar A,\bar Z$ for the suspended
cogenerators, of degrees $4,4,7$, respectively.
The rational source group is $\SU(2)_{\QQ}\simeq K(\QQ,3)$,
with exterior coalgebra $C=\QQ[E_3]$ and
$\Delta E_3=E_3\otimes1+1\otimes E_3$.
The target Quillen model of $S^7$ has a single generator
$Z_6$ and no brackets.  Its convolution with $C$ supplies
the uncontracted generator $Z_6$ and the coefficient
$A_3$ of $E_3$; the base of the homotopy quotient
supplies $U_3$.  Precomposition by primitive multiplication
then gives the \emph{only} nonzero suspended Taylor coefficient
\begin{equation}\label{eq:ex-SU2-S7-quillen-full}
 q_2(\bar U\odot\bar A)=\bar Z.
\end{equation}
All $q_1$ and $q_m$ for $m\ge3$ vanish.  There is no possible
nonzero iterated bracket since $\bar Z$ is never an input, so the
associated coderivation obeys $Q^2=0$.
Conversely the Chevalley--Eilenberg cochains of this model are
\[
 C^\bullet_{\mathrm{CE}}(L)
 =\bigl(\QQ[u_4,a_4]\otimes\Lambda(z_7),D\bigr),
 \qquad Dz_7=u_4a_4,
\]
exactly \eqref{eq:ex-SU2-S7}, with the symmetric pairing
$\langle u_4a_4,\bar U\odot\bar A\rangle=1$.
This is a strict Sullivan--Quillen DGCA identification.
The underlying free mapping space instead has $Dz_7=0$:
the bracket $[U_3,A_3]$ and its Whitehead-product interpretation
arise \emph{from the homotopy quotient}, not from the target sphere.

\smallskip 
The single mixed operation \eqref{eq:ex-SU2-S7-quillen-full} transposes to $Dz_7=u_4a_4$ in \eqref{eq:ex-SU2-S7}; thus the CE and Sullivan models agree under $\QQ[u_4]$.
\end{example}

\begin{example}[\bf $\SU(2)$ acting on $S^4$: a non-simply-connected model]
\label{ex-SU2-S4}

Take the original generators $x_4,y_7$ with $dy_7=x_4^2$.
Since $|s|=-3$, both $a_1=sx_4$ and $b_4=sy_7$ survive.
The free mapping-space model has
$D_{\mathrm{map}}y_7=x_4^2$ and
$D_{\mathrm{map}}b_4=-2x_4a_1$; the homotopy quotient introduces
$u_4$ and the additional terms $u_4a_1$ in $Dx_4$ and
$u_4b_4$ in $Dy_7$.  Thus both the target's quadratic
relation and the source-translation action are visible separately.
The connected cyclification is
\begin{equation}\label{eq:ex-SU2-S4}
 \Cyc^0_{W_{\SU(2)}}(M(S^4))
 =\big(\QQ[u_4,x_4,b_4]\otimes\Lambda(a_1,y_7),D\big)
\end{equation}
with
\begin{align*}
 Du_4&=Da_1=0,&Dx_4&=u_4a_1,\\
 Db_4&=-s(x_4^2)=-2x_4a_1,&
 Dy_7&=x_4^2+u_4b_4.
\end{align*}
For completeness, the nontrivial square checks are
\[
 D^2b_4=-2u_4a_1^2=0,\qquad
 D^2y_7=2x_4u_4a_1-2u_4x_4a_1=0.
\]
The generator $a_1$ is of degree one, so this example is connected
but not simply connected. Algebraically, the minimal model predicts
rational homotopy generators in degrees $1$, $4$ (three of them),
and $7$. Its Quillen model has corresponding generators in
homological degrees $0$, $3$ (three of them), and $6$. All displayed
differentials are quadratic: the Quillen model has a nonzero binary
bracket (for instance, dual to $Dx_4=u_4a_1$), but no higher brackets.
The coefficient $2$ in $Db_4$ is fixed by the derivation rule and
matches the term $x_4^2$ in the original sphere model.

\smallskip\noindent\emph{Complete Quillen model.}
The Quillen generators dual to $a_1,u_4,x_4,b_4,y_7$ are
$A_0,U_3,X_3,B_3$, $Y_6$, respectively.  The degree-zero
generator $A_0$ records the rational fundamental group of the
connected cyclification component; the others encode three
rational classes in degree four and one in degree seven.
The target $S^4$ originally has the single nonzero symmetric
Taylor coefficient $q_2(\bar X^{\odot 2})=2\bar Y$.
The $\SU(2)$ exterior coalgebra $\QQ[E_3]$ creates the
coefficients $A,B$ and the classifying-space generator $U$.
The complete list in the unnormalized symmetric pairing of
\Cref{lem:qs-koszul-partition} is
\begin{equation}\label{eq:ex-SU2-S4-quillen-full}
\begin{aligned}
 q_2(\bar U\odot\bar A)&=\bar X,&
 q_2(\bar X\odot\bar A)&=-2\bar B,\\
 q_2(\bar X^{\odot 2})&=2\bar Y,&
 q_2(\bar U\odot\bar B)&=\bar Y.
\end{aligned}
\end{equation}
There are no unary or higher ($m\ge3$) Taylor coefficients.
The first and fourth operations arise from the
source-translation action of $\SU(2)$.
The third is inherited from the target differential
$dy_7=x_4^2$, and the second is dual to
$Db_4=-2x_4a_1$.
In particular, the nontrivial square-zero relation on the
symmetric word $\bar U\odot\bar X\odot\bar A$ is the cancellation
\[
 q_2(\bar U\odot q_2(\bar X\odot\bar A))=-2\bar Y,
 \qquad q_2(\bar X\odot q_2(\bar U\odot\bar A))=2\bar Y,
\]
with the usual coderivation shuffle signs.  Its CE dual is exactly
$D^2y_7=2x_4u_4a_1-2u_4x_4a_1=0$.
The additional square-zero condition involving $Db_4$ is
$u_4a_1^2=0$, since $a_1$ is odd.
Transposing the four operations gives
\[
 Dx_4=u_4a_1,\quad Db_4=-2x_4a_1,
 \quad Dy_7=x_4^2+u_4b_4,
\]
with $Da_1=Du_4=0$; the factorial $2!$ in
$q_2(\bar X^{\odot 2})$ accounts for the coefficient one
of $x_4^2$ in $Dy_7$.
Hence the CE cochains of the displayed minimal $L_\infty$-algebra
are \emph{isomorphic} to \eqref{eq:ex-SU2-S4}.
The action of $A_0$ on the other Quillen generators is nilpotent:
the only nonzero brackets with $A_0$ take $U_3$ to $X_3$
and $X_3$ to $B_3$, and further brackets with $A_0$ vanish.

\smallskip 
The CE transpose of the four operations in \eqref{eq:ex-SU2-S4-quillen-full} is precisely \eqref{eq:ex-SU2-S4}, including the coefficient $2$ and the displayed $D^2y_7$ cancellation. This identifies the models under $\QQ[u_4]$.
\end{example}

\begin{example}[\bf $\SU(3)$ cyclification of $S^4\times S^7$: compatibility with tensor product]
\label{ex-SU3-S4timesS7}
$\,$

\noindent Let $M(S^4\times S^7)=
(\QQ[x_4]\otimes\Lambda(y_7,z_7),dy_7=x_4^2,\ dz_7=0)$.
Write $a_1=s_3x_4$, $b_4=s_3y_7$, $c_2=s_5y_7$ and
$r_4=s_3z_7$, $q_2=s_5z_7$; all other contractions
have nonpositive degree. The Sullivan differential is
\begin{equation}\label{eq:ex-SU3-S4timesS7}
\begin{aligned}
 Du_4&=Dv_6=Da_1=Dc_2=Dr_4=Dq_2=0,\\
 Dx_4&=u_4a_1,& Db_4&=-2x_4a_1,\\
 Dy_7&=x_4^2+u_4b_4+v_6c_2,&
 Dz_7&=u_4r_4+v_6q_2.
\end{aligned}
\end{equation}
The same $u_4,v_6$ act on both target factors. Thus, with
$A=\QQ[u_4,v_6]$, the cyclification model decomposes as a tensor product
over the common base algebra $A$:
\begin{equation}\label{eq:ex-SU3-product-over-base}
 \Cyc^0_{W_{\SU(3)}}(M(S^4\times S^7))
 \cong
 \Cyc^0_{W_{\SU(3)}}(M(S^4))\otimes_A
 \Cyc^0_{W_{\SU(3)}}(M(S^7)).
\end{equation}
Topologically this reflects the diagonal action and a homotopy
pullback over $B\SU(3)$, under the relative comparison hypotheses.

The shifted-dual Quillen generators are
$U_3,V_5,X_3,A_0,B_3,C_1,R_3,Q_1,Y_6,Z_6$.
The complete nonzero suspended coefficients are
(there are no unary or higher operations)
\begin{equation}\label{eq:ex-SU3-S4timesS7-quillen-full}
\begin{aligned}
q_2(\bar U\odot\bar A)&=\bar X,&
q_2(\bar X\odot\bar A)&=-2\bar B,&
q_2(\bar X^{\odot 2})&=2\bar Y,\\
q_2(\bar U\odot\bar B)&=\bar Y,&
q_2(\bar V\odot\bar C)&=\bar Y,&
q_2(\bar U\odot\bar R)&=\bar Z,&
q_2(\bar V\odot\bar Q)&=\bar Z.
\end{aligned}
\end{equation}

\medskip 
The seven operations in \eqref{eq:ex-SU3-S4timesS7-quillen-full} transpose term by term to \eqref{eq:ex-SU3-S4timesS7}; the base generators are shared, so the comparison is under the single algebra $A$ as in \eqref{eq:ex-SU3-product-over-base}.
\end{example}

\begin{example}[\bf The exceptional group $G_2$: a degree-cutoff phenomenon]
\label{ex-G2-S4}

Here $H^*(G_2;\QQ)=\Lambda(\alpha_3,\beta_{11})$ and
$M(BG_2)=\QQ[u_4,v_{12}]$. For $S^4$, contraction by the
degree-eleven primitive kills every target generator in the
positive-degree quotient. Consequently
\begin{equation}\label{eq:ex-G2-cutoff}
 \Cyc^0_{W_{G_2}}(M(S^4))
 \cong\Cyc^0_{W_{\SU(2)}}(M(S^4))\otimes\QQ[v_{12}],
 \qquad Dv_{12}=0.
\end{equation}
The additional Quillen generator $V_{11}$ is central, and the four operations are those in \eqref{eq:ex-SU2-S4-quillen-full}. Thus the CE algebra splits as in \eqref{eq:ex-G2-cutoff}; this model-level splitting does not identify $G_2$ with $\SU(2)\times S^{11}$ as a group.
\end{example}

\subsection{Higher groups: rational cyclifications of connected covers}
\label{sec:higher-groups}

\subsubsection{Rational Whitehead towers}
\label{subsec:higher-towers}

For $G$ a compact\footnote{For the noncompact case, one can reduce to the maximal compact subgroups in the sense of \cite{Shim}.}
connected Lie group, 
we write $G\langle k\rangle\to G$ for the $k$-connected cover:
$\pi_i(G\langle k\rangle)=0$ for $i\leq k$, while the map induces
isomorphisms on $\pi_i$ for $i>k$. In the orthogonal \emph{Whitehead tower},
$\String(n)\simeq O(n)\langle3\rangle\simeq\Spin(n)\langle3\rangle$
for $n=5,7,9$. For $n = 9$ the subsequent stages are
$\Five(9)\simeq O(9)\langle7\rangle\simeq\Spin(9)\langle7\rangle$
and $\Nine(9)\simeq O(9)\langle11\rangle\simeq\Spin(9)\langle11\rangle$.
The $O(n)$ and $\Spin(n)$ descriptions
agree here because $\Spin(n)\to O(n)$ induces isomorphisms on $\pi_i$
for $i\geq2$. Delooping gives
$B(G\langle k\rangle)\simeq(BG)\langle k+1\rangle$;
thus the corresponding $BO(n)$-cover indices are $4$, $8$, and $12$.
The notation in \cite{SSS3,9brane} instead labels a cover by its first
possibly nonzero homotopy degree, shifting each bracket index here
up by one. In particular, their stable $B\String\simeq BO\langle8\rangle$
uses this shifted indexing and a stable vanishing interval; it is
our $BO\langle7\rangle\simeq BO\langle4\rangle$ in the stable tower.
For every $n$, these intermediate stages need not
be homotopy equivalent integrally. Rationally, however,
only the degrees of the surviving primitive generators
matter; see \cite{SW18,SSS3,9brane}.

\smallskip
For a fixed $\Spin(n)$, the connected-cover stages have only finitely many
rational primitive generators. This is distinct from the stable group, where
infinitely many degrees may survive and completed models may be needed.
For instance $\String(7)$ has rational primitive degrees $7,11$, while
$\String(9)$ has $7,11,15$; hence the value of $n$ needs to be specified when listing the rational primitive degrees of these
higher connected covers.

\begin{remark}[Rational models of connected covers]
\label{rem:rational-connected-covers}
For a compact connected Lie group with primitive degrees $d_i$, the
rational classifying space of $G\langle k\rangle$ retains the
generators $u_i$ for $d_i> k$. Indeed, the product decomposition
of $(BG)_{\QQ}$ identifies the delooped cover map with the inclusion
of these factors, equivalently the homotopy fiber of projection
onto the remaining factors. If a stage kills the classes indexed by
$J$, its relative model is the Koszul extension
\[
 \QQ[u_1,\ldots,u_r]\ \xrightarrow{\qquad}
 \Bigl(\QQ[u_1,\ldots,u_r]\otimes\Lambda(t_j:j\in J),\
             Dt_j=u_j\Bigr).
\]
Each pair $(t_j,u_j)$ is acyclic; canceling them gives the polynomial
algebra on the surviving classes. Equal-degree independent primitives
are counted separately, including an Euler generator when present.
For $\Spin(9)$ the successive rational stages remove the classes in
degrees $4,8,12$, represented by $p_1,p_2,p_3$ up to nonzero
rational multiples and earlier classes. Thus the primitive degrees
at the String, Fivebrane, and Ninebrane stages are $(7,11,15)$,
$(11,15)$, and $(15)$ respectively \cite{SW18,SSS3,9brane}.
\end{remark}

\subsubsection{Topological realization for rationalized
higher-group inputs}
\label{subsec:higher-rational-realization}


Throughout this subsection, we consider higher groups
through their underlying homotopy types, retaining their
deloopings. Let $K$ be a simply connected cover of
a compact connected Lie group obtained at a finite
stage of its Whitehead tower. By \Cref{rem:rational-connected-covers}, we may choose
a pointed weak equivalence
\begin{equation}\label{eq:higher-HQ}
 (BK)_{\QQ}\simeq
 \prod_{i=1}^r K(\QQ,d_i+1),
 \qquad d_i\geq 3\text{ odd},
\end{equation}
where the $d_i$ are the degrees of the surviving
rational primitive generators.
Let $L$ be the abelian $\Li$-algebra with zero
differential on generators of homological degrees $d_i$.
As in \Cref{sec:universal-bundle}, we take
\[
 BT=\MC_\bullet(L),\qquad
 T=\MC_\bullet(\susp L).
\]
Looping \eqref{eq:higher-HQ} identifies
\[
 K_{\QQ}\simeq\Omega((BK)_{\QQ})
 \simeq T\simeq\prod_{i=1}^r K(\QQ,d_i)
\]
as group objects in spaces.
In particular, $T$ is a strict simplicial abelian
group, so its action on $\Map(T,X_{\QQ})$ by
source translation is defined in the ordinary sense.

This applies to the String, Fivebrane,
and Ninebrane covers for finite $n$; see
\cite[Propositions~3 and~4]{SW18}.

The rational Hopf model of $T$
and the model of its classifying space $BT$ are
\begin{equation}\label{eq:higher-finite-Hopf}
 B=(\Lambda(t_1,\ldots,t_r),0),\qquad
 A=(\QQ[u_1,\ldots,u_r],0),
 \qquad |t_i|=d_i,\quad |u_i|=d_i+1,
\end{equation}
where $\Delta t_i=t_i\otimes1+1\otimes t_i$.
Here $B$ has \emph{finite total dimension} $2^r$, notwithstanding that
$T$ is not a finite CW complex.  The universal principal bundle is modeled
by $(A\otimes B,D)$ with $Dt_{i}=u_{i}$.

\begin{prop}[Quillen and Sullivan models for rationalized higher-group inputs]
\label[proposition]{prop:higher-rational-comparison}\label[proposition]{prop:higher-quillen-comp}
With the notation above, let $Y$ be a simply connected
rational space with finitely many nonzero,
finite-dimensional homotopy groups. By our choice
of $T$, we have
\[
 \Cyc_K^{\QQ}(Y)\simeq
 \Cyc_T^0(Y)=ET\times_T\Map_0(T,Y).
\]
Let $M$ be a minimal Quillen model of $Y$.
Then $\Cyc_L^0(M)\to L$ is a Quillen model of
\[
 \Cyc_T^0(Y)\longrightarrow BT.
\]
In particular, if $C^\bullet_{\mathrm{CE}}(M)=(\Lambda V,d)$ and
$W_K=\langle u_1, \dots, u_{r}\rangle$, then the minimal Sullivan model under
$A$ is
\begin{equation}\label{eq:higher-realization-model}
 M\bigl(\Cyc^{\QQ}_K(Y)\bigr)\cong_A\Cyc_{W_K}^0(\Lambda V,d).
\end{equation}
The algebra on the right retains exactly the coefficients $s_Iv$ of
positive degree, and its differential is
\begin{equation}\label{eq:higher-realization-diff}
 Du_i=0,\qquad Dv=dv+\sum_i u_i s_i v,\qquad
 Ds_i=-s_iD.
\end{equation}
\end{prop}
\begin{proof}
By the proof of \Cref{thm:quillen-totalization},
the universal principal $T$-bundle is modeled by
\[
 \MC_\bullet(E_L)\longrightarrow\MC_\bullet(L)=BT.
\]
We apply the representability argument of
\Cref{thm:quillen-cyclification} directly over $BT$.

Let $Z\to BT$ be a pointed connected nilpotent
rational space of finite type, modeled by an
$\Li$-morphism $P\to L$. We have natural weak
equivalences
\[
\begin{aligned}
\mathbf R\Map_{\mathrm{Top}_*/BT}
 \bigl(Z,\Cyc_T^0(Y)\bigr) \;\;
&\simeq \;\;
 \mathbf R\Map_{T/\mathrm{Top}_*}
 (\Tot_{BT}(Z),Y)\\
&\simeq \;\;
 \mathbf R\underline{\Hom}_{\susp L/\Li\Alg}
 (\Tot_L(P),M)\\
&\simeq \;\;
 \mathbf R\underline{\Hom}_{\Li\Alg/L}
 \bigl(P,\Cyc_L^0(M)\bigr)\\
&\simeq \;\;
 \mathbf R\Map_{\mathrm{Top}_*/BT}
 \Big(Z,\MC_\bullet\bigl(\Cyc_L^0(M)\bigr)\Big).
\end{aligned}
\]
These follow, respectively, from
\Cref{prop:top-component-correspondence},
\eqref{eq:quillen-totalization-pullback} and
\Cref{lem:quillen-relative-nerve}(ii),
\Cref{cor:relative-derived-representability},
and Lemma \ref{lem:quillen-relative-nerve}(i).

Both representing objects are connected nilpotent
rational spaces of finite type.
Indeed, $B$ and $M$ are finite-dimensional, so
$\Map_0(T,Y)$ has these properties by
\cite[Theorems~1.4 and~1.5]{Berglund11}.
The same holds for its homotopy quotient since
$BT$ is simply connected and rational of finite type.
On the algebraic side, $\Cyc_L^0(M)$ is connected
and finite-dimensional. Its nilpotence follows from
the nilpotence of $M$ and the fact that the action
of $L$ on the convolution algebra lowers exterior
length.

Taking $\pi_0$ and applying the Yoneda lemma gives
a weak equivalence over $BT$
\[
 \Cyc_T^0(Y)\simeq\MC_\bullet(\Cyc_L^0(M)).
\]
The Sullivan model now follows from
\Cref{thm:qs-CE-isomorphism}, and its minimality
from the Sullivan ordering in the proof of
\Cref{thm:top-model-derived-new}.
\end{proof}


\subsection{Examples of rational connected covers}\label{sec:higher-examples}
In the following examples the group and target are rationalized before
forming the mapping space and its homotopy quotient, as in
\eqref{eq:rational-only-cyclification}. We use the same notation for
the calculation as in the compact Lie group examples. When we also
display an algebra for a formal nonzero coefficient, the statement
about that algebra is separate from the constant-component theorem.

\subsubsection{The homotopy quotient in the higher-group examples}
\label{subsec:higher-borel-explicit}

The characteristic-class terms in the examples below are not part of
ordinary mapping-space models.  They arise specifically from the homotopy
quotient by translation of the rationalized higher group.  We spell out
this distinction because, for a higher connected cover, it is easy to
mistake the polynomial classes of $(BK)_{\mathbb Q}$ for independent
parameters adjoined to a free mapping-space model.

\begin{remark}[Which space does the higher group act on?]
    The action inherent in $G$-cyclification is always the \emph{source-translation}
action on a mapping space. For the simplicial abelian group $T$ chosen above, the source-translation action is given by
\begin{equation}\label{eq:higher-translation-on-maps}
 T\times\operatorname{Map}(T,X_{\mathbb Q})\longrightarrow
 \operatorname{Map}(T,X_{\mathbb Q}),\qquad
 (g\cdot f)(h)=f(g^{-1}h).
\end{equation}
\end{remark}

Recall the Hopf algebra $B$ and the polynomial
algebra $A$ of \eqref{eq:higher-finite-Hopf}.
The primitive coproduct on $B$ encodes translation
on $T$.
If $M(X_{\mathbb Q})=(\Lambda V,d_X)$,
then the \emph{free mapping-space} model of the constant component has
formal generators $v_I=s_Iv$ of positive degree, with
$|s_i|=-d_i$, and differential $D_{\mathrm{map}}$ obtained by applying
the contractions to $d_X$.  In contrast, the \emph{homotopy
quotient} is modeled over $A$ by
\begin{equation}\label{eq:higher-borel-comparison}
\begin{aligned}
 \operatorname{Map}_0(T,X_{\mathbb Q})
 &\longleftrightarrow
   (\Lambda V_I^{>0},D_{\mathrm{map}}),\\
 ET\times_T\operatorname{Map}_0(T,X_{\mathbb Q})
 &\longleftrightarrow
 \Big(A\otimes\Lambda V_I^{>0},\;
 D_{\cyc}=D_{\mathrm{map}}+\sum_i u_{i}s_i\Big).
\end{aligned}
\end{equation}
Here $\Lambda V_I^{>0}$ denotes the free graded-commutative algebra
on the surviving positive-degree coefficients, with the connected
differential quotient understood as in
\cref{subsec:higher-rational-realization}.

\begin{remark}[Two distinct meanings of ``action'']
In every higher-group example in this section, the \emph{specified}
action is the left action of $T$ on $\operatorname{Map}(T,X_{\mathbb Q})$
by precomposition with left translation on the \emph{source}
$T$. There is no prescribed homotopy action
$\alpha:T\times X_{\mathbb Q}\to X_{\mathbb Q}$ on the target.
In particular, the two Borel constructions
\[
 \underbrace{ET\times_T\operatorname{Map}_0(T,X_{\mathbb Q})}
 _{\text{source-translation cyclification}}
 \qquad\text{and}\qquad
 \underbrace{ET\times_T X_{\mathbb Q}}_{\text{equivariant target}}
\]
should not be conflated: the second requires an \emph{additional}
choice of $\alpha$, whereas the first is canonical for a grouplike
source $T$ and an arbitrary target $X_{\mathbb Q}$.
Even a \emph{trivial} target action does not identify these two
constructions in general.

A genuine target action, when independently specified, yields an
\emph{orbit-map} comparison. For a strict group model with action
$g\cdot x=\alpha(g,x)$, set
\begin{equation}\label{eq:higher-orbit-source-comparison}
 j_\alpha(x)(h)=h^{-1}\cdot x,
 \qquad
 j_\alpha(g\cdot x)=g\cdot j_\alpha(x).
\end{equation}
Hence there is a map of Borel constructions
\[
 X_{\mathbb Q}\sslash_\alpha T
 \longrightarrow \operatorname{Map}(T,X_{\mathbb Q})\sslash T.
\]
For a homotopy-coherent action, this is interpreted in equivariant
homotopy theory. It generally lands in the component of the
\emph{orbit map} $h\mapsto h^{-1}\cdot x$, which need not be the
constant component used in the examples below.
For instance, a model of the higher-group projection
$\String(5)\to\Spin(5)$ permits pulling back the standard action
of $\Spin(5)$ on $S^4\cong\Spin(5)/\Spin(4)$; this is a
\emph{separately supplied target action}, not part of
$\String(5)$-cyclification. 
\end{remark}

In the next two subsections, the rational primitive
generators of each group under consideration have
pairwise distinct degrees. We therefore find it
convenient to index the generators and contractions
by degree rather than by their position in a list.
Thus, for a primitive generator $t_d$ of degree $d$,
we write $s_d$ for the corresponding contraction of
degree $-d$ and $u_{d+1}$ for the corresponding
universal characteristic class of degree $d+1$,
so that $Dt_d=u_{d+1}$.

\subsubsection{Probing the $\String(n)$-cyclifications of $S^4$
for $n=5,7,9$}
\label{subsec:higher-String-rank-S4}

\paragraph{$\String(9)$-cyclification of $S^4$---which action?}
\label{higher-S4}
Here $G=\String(9)$ specifies the \emph{domain} of the maps; it does
\emph{not} specify an action of $\String(9)$ on $S^4$ itself.  Put
$T=\String(9)_{\mathbb Q}$, with rational primitive degrees $7,11,15$.
The cyclification is
\[
 \operatorname{Cyc}^{\mathbb Q}_{\String(9)}(S^4)
 :=ET\times_T\operatorname{Map}_0(T,S^4_{\mathbb Q}),
 \qquad (g\cdot f)(h)=f(g^{-1}h).
\]

The target has Sullivan model
\[
 M(S^4)=\big(\mathbb Q[x_4]\otimes\Lambda(y_7),d\big),
 \qquad |x_4|=4,\ |y_7|=7,\quad dy_7=x_4^2.
\]
Contraction by the primitive classes of $T$ lowers degree by $7,11,15$.
The candidate coefficients have degrees
\[
 |s_7x_4|=-3,\qquad |s_7y_7|=0,\qquad
 |s_{11}y_7|=-4,\qquad |s_{15}y_7|=-8;
\]
all other nonempty contractions have negative degree.  The zero-degree
coefficient $s_7y_7$ is specialized to zero in the \emph{constant-map
component}, and no positive-degree contraction survives. Therefore the
free mapping-space model of that component is just $M(S^4)$.

Taking the homotopy quotient nevertheless introduces the base
classes $u_8,u_{12},u_{16}$, but the source-translation term
$\sum_{d \in \{7,11,15\}} u_{d+1}s_{d}$ vanishes on the surviving generators.  Hence
\begin{equation}\label{eq:higher-String9-S4}
 \Cyc^0_{W_{\String(9)}}(M(S^4))
 =\bigl(\mathbb Q[u_8,u_{12},u_{16},x_4]\otimes\Lambda(y_7),D\bigr),
 \quad Dy_7=x_4^2,
\end{equation}
with all other generators closed.  In the rational-input range of the
comparison theorem, this models the rational splitting
\[
 \operatorname{Map}_0(T,S^4_{\QQ})\sslash T
 \simeq S^4_{\QQ}\times BT.
\]
This \emph{degree-cutoff} splitting of the constant component does not
assert that $\String(9)$ acts trivially on $S^4$: no target action was
specified in the first place.  Nonconstant mapping components can behave
differently, since the degree-zero coefficient $s_7y_7$ may then take
nonzero values.

\begin{remark}[Contrast with a genuine sphere action]
The action of $\Spin(5)$ on the homogeneous sphere gives a different
Borel construction:
\[
 S^4=\Spin(5)/\Spin(4),\qquad S^4\sslash\Spin(5)\simeq B\Spin(4).
\]  Although
$\String(9)\to\Spin(9)$ is the higher connected-cover map, it gives
no canonical map to $\Spin(5)$ defining that sphere action.
The two Borel constructions should therefore not be identified.
For a genuine higher-group action on $S^4$, one may instead pull back
the standard sphere action along the cover
$\String(5)\to\Spin(5)$; this 
gives an orbit-map comparison with a
(possibly nonconstant) mapping component, not the models above.
For the genuine $\Spin(5)$-action and its
characteristic-class correction, cf.\
\cite[Lemma~2.7 and Proposition~2.5(ii)]{FSS19b}.
\end{remark}

\vspace{-4mm} 
\paragraph{Comparing $\String(5)$, $\String(7)$, and $\String(9)$ on $S^4$.}
\smallskip
\noindent
For $n=5,7,9$ let $T_n=\String(n)_{\mathbb Q}$. Recall that the
$G$-cyclification uses the action on the \emph{mapping space}
\[
 (g\cdot f)(h)=f(g^{-1}h),\qquad
 T_n\curvearrowright\operatorname{Map}(T_n,S^4_{\mathbb Q}).
\]
Their rational primitive
degrees, and the corresponding rational characteristic classes, are
\[
\begin{array}{ccc}
\rowcolor{lightgray} T_n&H^*(T_n;\mathbb Q)&H^*(BT_n;\mathbb Q)\\\hline
T_5&\Lambda(t_7)&\mathbb Q[u_8]\\
\rowcolor{lightgray} T_7&\Lambda(t_7,t_{11})&\mathbb Q[u_8,u_{12}]\\
T_9&\Lambda(t_7,t_{11},t_{15})&\mathbb Q[u_8,u_{12},u_{16}]
\end{array}
\]
Here the $u_{4j}$ are normalized rational Pontryagin classes; the rank
of the underlying vector bundle bounds which of them exist.
Since the lowest nonzero rational primitive degree is $7$, no
\emph{positive-degree} contraction of either $x_4$ or $y_7$ survives in $M(S^4)=(\mathbb Q[x_4]\otimes\Lambda(y_7),dy_7=x_4^2)$.
The one nonnegative contracted coefficient is
$c_0=s_7y_7$, of degree zero.

\smallskip\noindent\emph{Constant components.}
Setting $c_0=0$ gives, uniformly,
\begin{equation}\label{eq:three-string-constant-S4}
 \Cyc^0_{W_{\String(n)}}(M(S^4))=
 \bigl(H^*(BT_n;\mathbb Q)\otimes
     \mathbb Q[x_4]\otimes\Lambda(y_7),D\bigr),
 \qquad Dy_7=x_4^2,
\end{equation}
with all other generators closed. Thus
\[
 \operatorname{Cyc}^{\mathbb Q}_{\String(n)}(S^4)\simeq
 S^4_{\mathbb Q}\times BT_n
\]
under the rational-input comparison hypotheses. The sole difference
between the three stages is the presence of the additional independent
base classes $u_{12}$ and $u_{16}$; no Pontryagin coupling is introduced
in this constant component.

\smallskip\noindent\emph{Nonconstant mapping components.}
For the classical rational homotopy theory of components of free
mapping spaces into spheres, see \cite{MR85}.
Here we also examine how the contribution of the
source-translation action to the Sullivan differential
varies with the component.
A Sullivan representative of a map $f_\lambda:T_n\to S^4_{\mathbb Q}$
may be chosen as
\[
 f_\lambda^*(x_4)=0,\qquad
 f_\lambda^*(y_7)= - \lambda t_7,\quad\lambda\in\mathbb Q.
\]
The sign follows from the evaluation convention
\eqref{eq:qs-exp-evaluation-precise}.
Thus the degree-zero coefficient $c_0$ records its component. Specializing $c_0=\lambda$ in the algebraic
$T_n$-cyclification gives the DGCA 
\begin{equation}\label{eq:three-string-nonconstant-S4}
 (\mathcal A_{n,\lambda},D)=
 \bigl(H^*(BT_n;\mathbb Q)\otimes
       \mathbb Q[x_4]\otimes\Lambda(y_7),D\bigr),
 \qquad Dy_7=x_4^2+\lambda u_8.
\end{equation}
For $\lambda\ne0$, this DGCA is quasi-isomorphic to
\[
\begin{array}{cc}
\rowcolor{lightgray} T_5&\mathbb Q[x_4]\\
T_7&\mathbb Q[x_4,u_{12}]\\
\rowcolor{lightgray} T_9&\mathbb Q[x_4,u_{12},u_{16}]
\end{array}
\qquad |x_4|=4,
\]
by the relation $u_8=-\lambda^{-1}x_4^2$. The identification of these algebras with Sullivan
models of the corresponding nonconstant components
lies beyond the scope of the present paper.
For a treatment of arbitrary components of
$G$-cyclifications for connected Lie groups $G$
and $\QQ$-local targets, see \cite{FV}.

\smallskip\noindent\emph{A genuine action exists canonically for $\String(5)$.}
For comparison, we now return temporarily to the
original groups and sphere before rationalization.
The connected-cover map
$\String(5)\longrightarrow\Spin(5)\cong\Sp(2)$
allows us to pull back the standard action of
$\Spin(5)$ on $S^4 \cong\Spin(5)/\Spin(4)$.
The orbit construction induces
\[
 S^4\sslash\String(5)\longrightarrow
 \operatorname{Map}(\String(5),S^4)\sslash\String(5).
\]
The orbit map $\String(5)\to S^4$ is nontrivial on rational $\pi_7$:
$\String(5)\to\Spin(5)$ and $\Spin(5)\to S^4$ both induce
rational $\pi_7$-isomorphisms. Consequently it selects a
\emph{nonconstant} component, not the model in
\eqref{eq:three-string-constant-S4}.

The equivariant sphere has the homotopy-pullback description
\[
 S^4\sslash\String(5)
 \simeq B\String(5)\times^h_{B\Spin(5)}B\Spin(4).
\]
Set $u_8=p_2$ and let $x_4=e_4/2$ be the fiberwise-normalized
orientation generator of the four-sphere ($\int_{S^4}x_4=1$).
The restriction $p_2\vert_{B\Spin(4)}=e_4^2$ gives its relative
rational Sullivan model
\begin{equation}\label{eq:three-string5-orbit}
 \bigl(\mathbb Q[u_8,x_4]\otimes\Lambda(y_7),D\bigr),
 \qquad Dy_7=x_4^2-\tfrac14u_8.
\end{equation}
In particular $S^4\sslash\String(5)$ has rational cohomology
$\mathbb Q[x_4]$, with $u_8=4x_4^2$.
This independently establishes the characteristic-class correction in
the \emph{equivariant sphere} model. The orbit-to-cyclification map
provides the natural comparison to the corresponding nonconstant
cyclification component; it is separate from the general
constant-component theorem.

There is no analogous \emph{canonical} standard four-sphere action
induced by the covers $\String(7)\to\Spin(7)$ or
$\String(9)\to\Spin(9)$. A rational action through the common
$K(\mathbb Q,7)$ factor may be introduced after making additional
choices, but it is not part of the source-translation construction.


\smallskip\noindent\textbf{Explicit Quillen models for all three constant components.}
We now compute the Quillen $L_\infty$-models, using exactly the
suspended symmetric-coalgebra conventions of
\Cref{sec:direct-Quillen-Sullivan}.  For a Sullivan generator $v_k$ let
$\bar V_k$ denote its degree-$k$ linear dual in $E=L[-1]$, and
$V_{k-1}$ the corresponding homological generator of $L$.
The structure maps $q_m:S^m(E)\to E$ have degree $-1$; our unnormalized
symmetrized pairing produces the coefficient $m!$ from the monomial
$v^m$.  In particular, the coefficient one of $x_4^2$ transposes to
$q_2(\bar X_4^{\odot 2})=2\bar Y_7$.

\begin{equation}\label{eq:string-rank-S4-quillen-basis}
\begin{array}{cccc}
\rowcolor{lightgray} T_n&\textbf{Sullivan gen.}&\textbf{Homological Quillen gen.}&
     \textbf{Nonzero suspended oper.}\\\hline
 \String(5)_{\mathbb Q}&x_4,y_7,u_8&X_3,Y_6,U_7&q_2(\bar X_4^{\odot 2})=2\bar Y_7\\
\rowcolor{lightgray} \String(7)_{\mathbb Q}&x_4,y_7,u_8,u_{12}&X_3,Y_6,U_7,V_{11}&q_2(\bar X_4^{\odot 2})=2\bar Y_7\\
 \String(9)_{\mathbb Q}&x_4,y_7,u_8,u_{12},u_{16}&X_3,Y_6,U_7,V_{11},W_{15}&q_2(\bar X_4^{\odot 2})=2\bar Y_7.
\end{array}
\end{equation}

\medskip 
All $q_1$ and all $q_m$ for $m\geq3$ vanish.  Every Quillen generator
$U_7,V_{11},W_{15}$ that is present is central: neither its input nor
its output occurs in a nonzero operation.  Thus the full models split
\emph{as $L_\infty$-algebras}, not merely at the level of cohomology:
\begin{equation}\label{eq:string-rank-S4-quillen-split}
 L_{\String(n),S^4}^{0}
 \cong L_{S^4}\oplus\bigoplus_{4j\in I_n}\mathbb Q P_{4j-1},
 \qquad
 I_5=\{8\},\ I_7=\{8,12\},\ I_9=\{8,12,16\},
\end{equation}
where $L_{S^4}=\mathbb Q\{X_3,Y_6\}$ has
$q_2(\bar X_4^{\odot 2})=2\bar Y_7$.
The CE algebra of this direct sum is
\begin{equation}\label{eq:string-rank-S4-CE-check}
 CE(L_{\String(n),S^4}^0)
 \cong\left(\mathbb Q[u_{4j}:4j\in I_n,x_4]
 \otimes\Lambda(y_7),\ Dy_7=x_4^2\right),
\end{equation}
precisely \eqref{eq:three-string-constant-S4}.  In particular, the CE
differential sees neither the extra Pontryagin generators nor any
bracket coupling them to the four-sphere sector; this is the Quillen
form of the degree cutoff $|s_7y_7|=0$.

\smallskip
For all three values of $n$, the generatorwise CE--Sullivan comparison is the common model \eqref{eq:string-rank-S4-CE-check}, with base classes indexed by $I_n$ in \eqref{eq:string-rank-S4-quillen-split}.

\smallskip\noindent\emph{Notation for the $L_\infty$ operations.}
The suspended Quillen space is $E=L[-1]$, and
$q_m:S^m(E)\to E$ denotes the degree-$-1$ Taylor coefficient of its
square-zero coalgebra coderivation.  Thus $q_1:E\to E$ is the
\emph{unary differential}, $q_2$ is the suspended binary bracket,
and $q_m$ for $m\ge3$ are the higher brackets. In these
formulas $\odot$ denotes the graded symmetric product of suspended
inputs. In particular, $\bar X_4^{\odot 2}$ need not vanish since
$|\bar X_4|$ is even.
Our CE pairing is \emph{unnormalized}: it sums over all graded
permutations, with no division by $m!$.  Hence a monomial $x^m$
with coefficient one, for an even generator $x$, contributes
$q_m(\bar X^{\odot m})=m!\,\bar Y$ when $Dy$ contains $x^m$;
a linear monomial $\lambda u$ contributes
$q_1(\bar U)=\lambda\bar Y$ without an extra factor.
This explains both the factor $2$ and the occurrence of $q_1$
in the following equation; see also
\Cref{lem:qs-koszul-partition} for the general pairing rule.

\smallskip\noindent\textbf{Formal nonconstant components and their unary operation.}
For the \emph{algebraic} specialization $c_0=\lambda$ in
\eqref{eq:three-string-nonconstant-S4}, the underlying graded Quillen
basis is unchanged, but the coderivation has
\begin{equation}\label{eq:string-rank-S4-nonconstant-quillen}
 q_1(\bar U_8)=\lambda\bar Y_7,
 \qquad q_2(\bar X_4^{\odot 2})=2\bar Y_7,
\end{equation}
with all other Taylor coefficients zero.  Indeed, transposing the
linear term $\lambda u_8$ in $Dy_7$ gives exactly the \emph{unary}
operation $q_1(\bar U_8)=\lambda\bar Y_7$, whereas transposing
$x_4^2$ gives the quadratic operation.  On the homological Quillen
generators the unary differential has degree $-1$ and sends
$U_7\mapsto\lambda Y_6$.  The relations $q_1^2=0$ and
$q_1q_2+q_2q_1=0$ hold, since no operation has $Y_6$ as an input.
For $\lambda\ne0$ the linear pair $(U_7,Y_6)$ can be eliminated;
the minimal replacement is the abelian $L_\infty$-model on
\begin{equation}\label{eq:string-rank-S4-lambda-minimal}
 \begin{array}{cc}
\rowcolor{lightgray} \String(5)&X_3\\
 \String(7)&X_3,V_{11}\\
\rowcolor{lightgray} \String(9)&X_3,V_{11},W_{15}
 \end{array}
\end{equation}
matching the polynomial Sullivan cohomology of
\eqref{eq:three-string-nonconstant-S4}.  These are statements about
the displayed \emph{formal componentwise DGCAs}; a derived comparison
with the topological nonconstant mapping components is still required.
For the independently defined genuine $\String(5)$ \emph{target action},
\eqref{eq:three-string5-orbit} instead has the analogous Quillen
presentation $q_1(\bar U_8)=-\frac14\bar Y_7$ and
$q_2(\bar X_4^{\odot 2})=2\bar Y_7$.  This comparison is an equality
of the stated algebraic formulas, not a proof that the 
orbit-to-cyclification map is a componentwise equivalence.



\begin{table}[ht]
\begin{center}
\setlength{\tabcolsep}{4pt}
\renewcommand{\arraystretch}{1.2}
\begin{tabular}{ccc}
\rowcolor{lightgray}\bf Source group & \bf Base classes & \bf Nonzero differentials \\
\hline
$\String(5)_{\QQ}$ & $u_8$  & $Dy_7=x_4^2$ \\
\rowcolor{lightgray} $\String(7)_{\QQ}$ & $u_8,u_{12}$  & $Dy_7=x_4^2$ \\
$\String(9)_{\QQ}$ & $u_8,u_{12},u_{16}$  & $Dy_7=x_4^2$ 
\end{tabular}
\end{center}
\vspace{-6mm} 
\captionof{table}{\footnotesize {\bf Higher-group cyclifications of $S^4$.} The table records the source group
and the base classes and differentials of the \emph{constant} components. Every row uses source translation. No positive-degree contraction survives in any row.
Every displayed base class is closed,
and no base class couples to $x_4$ or $y_7$ in the differentials.
}
\end{table}

\subsubsection{$X=S^{19}$: one target throughout the String--Fivebrane--Ninebrane tower}
\label{subsec:higher-tower-S19}

For $\Spin(9)$, the finite list of rational primitive degrees is
$3,7,11,15$, dual under transgression to universal polynomial classes
of degrees $4,8,12,16$. Choosing rationally normalized classes $u_i$ gives

\begin{equation}\label{eq:higher-tower-table}
\begin{array}{ccc}
\rowcolor{lightgray} G & H^*(G;\mathbb Q) & M(BG)\\ \hline
\Spin(9) & \Lambda(t_3,t_7,t_{11},t_{15}) &
    (\mathbb Q[u_4,u_8,u_{12},u_{16}],0)\\
\rowcolor{lightgray} \String(9) & \Lambda(t_7,t_{11},t_{15}) &
    (\mathbb Q[u_8,u_{12},u_{16}],0)\\
\Five(9) & \Lambda(t_{11},t_{15}) &
    (\mathbb Q[u_{12},u_{16}],0)\\
\rowcolor{lightgray} \Nine(9) & \Lambda(t_{15}) &
    (\mathbb Q[u_{16}],0)
\end{array}
\end{equation}

\smallskip 
\noindent Here $u_{4j}$ is a nonzero rational multiple of the surviving Pontryagin
class $p_j$; integral normalizations such as $p_1/2$ are not used.
Notice in particular that the classifying-space generators have \emph{even}
degree and therefore generate polynomial, not exterior, algebras.

\medskip 
Fix $\Spin(9)$ and the \emph{same} target $X=S^{19}$ at all three levels.
The rational primitive degrees of $\String(9)$ are $7,11,15$. Set
\[
 a_{12}=s_7z_{19},\quad b_8=s_{11}z_{19},\quad
 c_4=s_{15}z_{19},\quad e_1=s_7s_{11}z_{19}.
\]
All other double contractions and the triple contraction have negative
degree, so they vanish after truncation. In this notation the three
connected algebraic cyclifications are as follows.

\begin{enumerate}[\bf (i)]
    \item 
\colorbox{lightgray}{String stage.}
\begin{equation}\label{eq:higher-String9-S19}
\begin{aligned}
 \Cyc^0_{W_{\String(9)}}(M(S^{19}))
 &=\bigl(\mathbb Q[u_8,v_{12},w_{16},a_{12},b_8,c_4]
       \otimes\Lambda(z_{19},e_1),D\bigr),\\
 Dz_{19}&=u_8a_{12}+v_{12}b_8+w_{16}c_4,\\
 Da_{12}&=-v_{12}e_1,\qquad Db_8=u_8e_1,\\
 Dc_4&=De_1=Du_8=Dv_{12}=Dw_{16}=0.
\end{aligned}
\end{equation}
Again $D^2z_{19}=0$ because the two $u_8v_{12}e_1$ terms cancel.
The $w_{16}$-direction has no surviving mixed contraction at this target
degree, but contributes to $Dz_{19}$.

\item \colorbox{lightgray}{Fivebrane stage.}
The degree-seven primitive has been removed. Thus
\begin{equation}\label{eq:higher-Five9-S19}
\begin{aligned}
 \Cyc^0_{W_{\Five(9)}}(M(S^{19}))
 &=\bigl(\mathbb Q[v_{12},w_{16},b_8,c_4]
       \otimes\Lambda(z_{19}),D\bigr),\\
 Dz_{19}&=v_{12}b_8+w_{16}c_4,\\
 Db_8&=Dc_4=Dv_{12}=Dw_{16}=0.
\end{aligned}
\end{equation}
Because the polynomial $v_{12}b_8+w_{16}c_4$ is not a zero divisor,
its cohomology ring is
\begin{equation}\label{eq:higher-Five9-coho}
 H^*\bigl(\Cyc^0_{W_{\Five(9)}}(M(S^{19}))\bigr)
 \cong\frac{\mathbb Q[v_{12},w_{16},b_8,c_4]}
 {\bigl(v_{12}b_8+w_{16}c_4\bigr)}.
\end{equation}
The degree-one mixed mapping generator is now absent.

\item \colorbox{lightgray}{Ninebrane stage.}
Only the degree-fifteen primitive survives:
\begin{equation}\label{eq:higher-Nine9-S19}
\begin{aligned}
 \Cyc^0_{W_{\Nine(9)}}(M(S^{19}))
 &=\bigl(\mathbb Q[w_{16},c_4]\otimes\Lambda(z_{19}),D\bigr),\\
 Dz_{19}&=w_{16}c_4,\qquad
 Dc_4=Dw_{16}=0,
\end{aligned}
\end{equation}
with
\begin{equation}\label{eq:higher-Nine9-coho}
 H^*\bigl(\Cyc^0_{W_{\Nine(9)}}(M(S^{19}))\bigr)
 \cong\frac{\mathbb Q[w_{16},c_4]}{(w_{16}c_4)}.
\end{equation}
\end{enumerate}

\vspace{-2mm} 
\noindent This comparison makes the Whitehead-tower effect explicit: removing a
primitive removes its base characteristic class, as well as every
contraction using that primitive. One should not infer that the resulting
cyclification spaces are equivalent, since the three groups and their
classifying spaces differ.

\medskip\noindent\textbf{Complete Quillen models and direct CE comparison for the $S^{19}$ tower.}
The target $M(S^{19})=(\Lambda(z_{19}),0)$ has an \emph{abelian}
Quillen model on $Z_{18}$.  For a primitive $t_d$ of the rational
higher group, convolution with the dual exterior coalgebra produces a
coefficient $s_dz_{19}$ with homological Quillen degree $18-d$;
for two distinct primitives it produces $s_ds_ez_{19}$ of degree
$18-d-e$, provided the corresponding Sullivan generator has
positive degree.  The classifying space of the rationalized higher group
contributes a Quillen generator in degree $d$,
dual to $u_{d+1}$. All these conventions agree with
\Cref{prop:higher-quillen-comp}.

\vspace{-2mm} 
\paragraph{The $\String(9)$ model.}
For \eqref{eq:higher-String9-S19}, the complete list of Quillen
homological generators is
\begin{equation}\label{eq:quillen-String9-S19-basis}
 (U_7,V_{11},W_{15},A_{11},B_7,C_3,E_0,Z_{18}),
\end{equation}
where $C_3$ is dual to $c_4=s_{15}z_{19}$ and $E_0$ to
$e_1=s_7s_{11}z_{19}$.  The complete operations are
\begin{equation}\label{eq:quillen-String9-S19-ops}
 \begin{aligned}
 q_2(\bar U_8\odot\bar A_{12})&=\bar Z_{19},&
 q_2(\bar V_{12}\odot\bar B_8)&=\bar Z_{19},&
 q_2(\bar W_{16}\odot\bar C_4)&=\bar Z_{19},\\
 q_2(\bar V_{12}\odot\bar E_1)&=-\bar A_{12},&
 q_2(\bar U_8\odot\bar E_1)&=\bar B_8.
 \end{aligned}
\end{equation}
The only nontrivial length-two bracket cancellation is again the
one involving $U,V,E$; the pair $W_{15},C_3$ gives an additional
binary bracket with output $Z_{18}$ but does not couple to $E_0$.
Transposition gives exactly
\[
 Dz_{19}=u_8a_{12}+v_{12}b_8+w_{16}c_4,\quad
 Da_{12}=-v_{12}e_1,\quad Db_8=u_8e_1,
\]
with the remaining differentials zero.  This is a literal
$CE(L_{\String(9),S^{19}})\cong\Cyc^0_{W_{\String(9)}}(M(S^{19}))$
in the conventions used in the paper.

\vspace{-3mm} 
\paragraph{The Fivebrane and Ninebrane models.}
Removing the degree-seven primitive of the group removes
$U_7,A_{11},E_0$ and all operations containing them.  For
$\Five(9)$, the full Quillen basis and operations are
\begin{equation}\label{eq:quillen-Five9-S19}
 \begin{gathered}
 L_{\Five(9),S^{19}}=\mathbb Q\{V_{11},W_{15},B_7,C_3,Z_{18}\},\\
 q_2(\bar V_{12}\odot\bar B_8)=\bar Z_{19},\qquad
 q_2(\bar W_{16}\odot\bar C_4)=\bar Z_{19}.
 \end{gathered}
\end{equation}
At the $\Nine(9)$ stage, only one primitive remains:
\begin{equation}\label{eq:quillen-Nine9-S19}
 \begin{gathered}
 L_{\Nine(9),S^{19}}=\mathbb Q\{W_{15},C_3,Z_{18}\},\\
 q_2(\bar W_{16}\odot\bar C_4)=\bar Z_{19}.
 \end{gathered}
\end{equation}
Again $q_1=q_m|_{m\ge3}=0$ in each case.  The corresponding CE
algebras have precisely the differentials
$Dz_{19}=v_{12}b_8+w_{16}c_4$ and $Dz_{19}=w_{16}c_4$,
respectively, recovering \eqref{eq:higher-Five9-S19} and
\eqref{eq:higher-Nine9-S19} without additional quasi-isomorphisms.
In both cases the Quillen generator $Z_{18}$ is a bracket output,
while the remaining generators have no brackets other than those
explicitly shown.

The complete $\String(9)$ operations in \eqref{eq:quillen-String9-S19-ops} transpose to \eqref{eq:higher-String9-S19}.
The Fivebrane and Ninebrane models are obtained by
deleting the corresponding primitive directions.
Table~\ref{TableS19} records the surviving generators
and nonzero differentials.

\begin{remark}[Comparison across stages and the role of the quotient]
The rational $S^{19}$ target has zero differential, and therefore the
\emph{free} constant-component mapping-space Quillen models for these
odd-sphere examples are abelian: there are no brackets from the
target itself.  All nonzero $q_2$ above are induced by the
\emph{source-translation homotopy quotient}; the inputs
$U_7,V_{11},W_{15}$ are the classifying-space directions.  The
Whitehead tower deletes complete columns of the convolution model,
including the mixed degree-zero generator at the Fivebrane stage.
The CE duality is therefore an \emph{exact algebraic comparison}
throughout these examples; its topological interpretation is subject
to the rational-input assumptions of
\Cref{prop:higher-rational-comparison}.  None of these brackets
requires an action of the higher group on the sphere itself.
\end{remark} 


The preceding models and the table below illustrate how
the base generators, mapping-space generators, and terms
in the cyclification differential disappear at successive
stages of the Whitehead tower. 

\medskip 
For $S^{19}$ abbreviate
$a_{12}=s_7z_{19}$, $b_8=s_{11}z_{19}$,
$c_4=s_{15}z_{19}$, and $e_1=s_7s_{11}z_{19}$.
The notation $v_{12},w_{16}$ for the degree-twelve and
degree-sixteen base classes follows the $S^{19}$ examples;
these are the classes denoted $u_{12},u_{16}$ in the preceding $S^4$ examples.

\begin{table}[ht]
\begin{center}
\setlength{\tabcolsep}{3.6pt}
\renewcommand{\arraystretch}{1.22}
\begin{tabular}{ccc}
\rowcolor{lightgray}
\bf Source group &
\bf Base \& contracted generators &
\bf Nonzero differentials \\
\hline
$\String(9)_{\QQ}$ & $u_8,v_{12},w_{16};\ a_{12},b_8,c_4,e_1$
 & $Dz_{19}=u_8a_{12}+v_{12}b_8+w_{16}c_4$;
 \\
 &&
 $Da_{12}=-v_{12}e_1$, $Db_8=u_8e_1$ \\
\rowcolor{lightgray} $\Five(9)_{\QQ}$ & $v_{12},w_{16};\ b_8,c_4$
 & $Dz_{19}=v_{12}b_8+w_{16}c_4$ \\
$\Nine(9)_{\QQ}$ & $w_{16};\ c_4$
 & $Dz_{19}=w_{16}c_4$ 
\end{tabular}
\vspace{-2mm} 
\captionof{table}{\footnotesize {\bf Cyclification of $S^{19}$ along the Whitehead tower.}
The table records the source group
and the contractions that survive in the \emph{constant} component.
Every row uses source translation.
The last column lists
the terms in the Sullivan differentials arising from the source-translation action.}
\label{TableS19}
\end{center}
\end{table}

\vspace{-1mm} 
All unlisted generator differentials in Table
\ref{TableS19}
vanish. In particular, the mixed degree-one coefficient $e_1$
and its two equations occur only at the String stage.
The new terms $u_{d+1}s_d$ result from the \emph{Koszul
transgression} $Dt_{d}=u_{d+1}$ in a model of the universal
principal $T$-bundle.  Consequently, merely tensoring the first
model with $A$ does \emph{not} generally give the homotopy quotient.
The identities $D_{\mathrm{map}}s_i=-s_iD_{\mathrm{map}}$ and
$s_is_j=-s_js_i$ ensure $D_{\cyc}^2=0$.

\subsubsection{A uniform formula for odd-sphere targets}
\label{subsec:higher-uniform}

Returning to our general indexing convention, let $K$
be a higher connected cover with rational primitive
generators $t_1,\ldots,t_r$ of positive odd degrees
$d_1,\ldots,d_r$, respectively. Set
$M(BK)=(\mathbb Q[u_{1},\ldots,u_{r}],0)$ with $|u_i|=d_i+1$.
If $X=S^{2q+1}$, then
$M(X)=(\Lambda(z_{2q+1}),0)$. Introduce formal odd contractions
$s_i$ of degree $-d_i$, satisfying $s_i^2=0$ and $s_is_j=-s_js_i$.
For an ordered subset $I=\{i_1<\cdots<i_k\}$ set
\[
 z_I=s_{i_1}\cdots s_{i_k}z_{2q+1},\qquad
 |z_I|=2q+1-\sum_{i\in I}d_i.
\]
The homotopy quotient contributes the characteristic classes $u_{i}$:
the unquotiented odd-sphere mapping model has zero differential, whereas
the $K_\QQ$-cyclification model obeys \eqref{eq:higher-recursion}.
The connected algebraic cyclification retains $z_I$ exactly when $|z_I|>0$,
together with the base classes $u_{i}$. With $z_\varnothing=z$, the
differential is the recursively defined graded derivation
\begin{equation}\label{eq:higher-recursion}
 D u_{i}=0,\qquad
 D z=\sum_i u_{i}s_iz,\qquad
 D(s_iv)=-s_i(Dv).
\end{equation}
All contractions act trivially on the base classes. This prescription is
consistent with the quotient by nonpositive-degree mapping generators.
The following uniform odd-sphere rule, based on \Cref{thm:qs-CE-isomorphism} and \Cref{prop:examples-degree-cutoff}, explains Table~\ref{TableS19}.

\begin{cor}[Algebraic odd-sphere formula]
\label{prop:higher-odd-sphere}
For the above data, \eqref{eq:higher-recursion} defines a minimal Sullivan algebra. The differential squares to zero.
In particular, a generator $u_{i}$ cannot enter any action term for
a target whose Sullivan generators all have degree at most $d_i$.
\end{cor}

\appendix
\section{The simplicial Sullivan correspondence with fixed fiber restriction}
\label{sec:derived-sullivan-currying-new}\label{sec:connected-sullivan-correspondence}
We establish a simplicially enriched
totalization--cyclification correspondence
for Sullivan models with fixed fiber restriction.
This correspondence is not used in the proofs
of the two topological realization theorems.
Using polynomial differential forms as in
\cite{Bousfield-Gugenheim,Hirschhorn03}, we adapt
the construction of Sullivan models for mapping
spaces due to Brown--Szczarba and Haefliger
\cite{BS,Haefliger} to the totalization setting.

Let $M=(S(V),d)$ be connected and minimal, and let $\rho:A\to N$ be
an augmented map of nonnegative DGCAs, with $N^0=\QQ$. Let $q_N:\Tot_A(N)\to B$ be the fiber map from
\eqref{eq:top-totalization-algebra}, and let
$c=\eta_B\varepsilon_M:M\to B$ be the constant map.
For augmented maps we use the simplicial frame
\[
 F_n^{\mathrm{aug}}(N):=(N\otimes\Omega_n)\times_{\Omega_n}\QQ
       =\QQ\oplus\big(\ker(\varepsilon_N)\otimes\Omega_n\big).
\]
The pullback requires the augmentation to be constant over the whole
simplex. For instance, $1\otimes\omega$ for a nonzero form of positive
degree has augmentation $\omega$ and is excluded. For maps under $A$
the structure map is the constant simplex $a\mapsto\rho(a)\otimes1$.

\begin{theorem}[Simplicial Sullivan correspondence]
\label{thm:simplicial-sullivan-new}\label{thm:connected-sullivan-currying}
There is a natural isomorphism of simplicial sets
\begin{equation}\label{eq:simplicial-sullivan-new}
 \sHom_{A/\DGCA^{\mathrm{aug}}}\big(\Cyc_W^0(M),N\big)
 \cong
 \operatorname{Fib}_{c}\!\Big(
     \sHom_{\DGCA}(M,\Tot_A(N))\longrightarrow\sHom_{\DGCA}(M,B)
 \Big).
\end{equation}
The fiber computes the homotopy fiber. In degree zero this identifies
strict augmented maps over $A$ with maps $h:M\to \Tot_A(N)$ satisfying $q_Nh=c$.
\end{theorem}
\begin{proof}
Write $t_I=t_{i_1}\cdots t_{i_k}$ for $I=\{i_1<\cdots<i_k\}$.
The finite exterior basis of $B$ gives every map
$h:M\to \Tot_A(N)\otimes\Omega_n$ a unique coefficient expansion on generators,
with exterior parameters on the left by graded tensor symmetry:
\[
 h(v)=\sum_I(-1)^{|I|(|I|+1)/2}\,t_I a_I(v),\qquad
 |a_I(v)|=|v|-\sum_{i\in I}d_i .
\]
To check the differential take the universal coefficients
$a_I(v)=s_Iv$ and put $\Theta=\sum t_i s_i$. The expansion is
$e^{-\Theta}v$ by \eqref{eq:qs-exp-evaluation-precise}. In the
total algebra $Dt_i=u_i$ and $[D,s_i]=0$ as a graded commutator;
hence $[D,\Theta]=\sum u_i s_i$, which commutes with $\Theta$.
It follows that $D(e^{-\Theta}v)=e^{-\Theta}(dv)$.
Comparing the $t_I$ coefficients now says precisely that
$v_I\mapsto a_I(v)$ commutes with \eqref{eq:sullivan-cyc-differential}.

The equation $(q_N\otimes1)h=c\otimes1$ says that every coefficient
on a generator lies in $\ker(\varepsilon_N)\otimes\Omega_n$.
Since $N^0=\QQ$, this has no terms of nonpositive cohomological
degree. Thus the coefficients factor through \eqref{vanish}, with
values in the augmented frame. Conversely, any augmented map from
that quotient over $A$ supplies coefficients satisfying the fixed
fiber condition. Expansion and extraction are inverse and commute with
pullback of polynomial forms, proving the simplicial assertion.

For the derived assertion, $M$ is cofibrant, $q_N$ is surjective,
and \eqref{vanish} is relative Sullivan over $A$ by the ordering in
Corollary~\ref{thm:top-model-derived-new}. The polynomial-form frames
are homotopically constant by the contraction of simplex forms;
boundary restrictions are surjections by extendability of forms.
The same assertions for the augmented frame follow by applying them
to the augmentation ideal and keeping the constants fixed. For
$q_N$, compatible boundary data and a target form lift simultaneously:
first lift along the graded surjection and then extend the difference
on the boundary with coefficients in its kernel. This gives a Reedy
fibration of frames. The simplicial-frame mapping theorem for cofibrant
sources \cite[Chs.~16--17]{Hirschhorn03} therefore makes the map on the
right a Kan fibration; its strict fiber computes the homotopy fiber.
\end{proof}

\smallskip 
\begin{remark}[The unrestricted algebraic adjunction]
There is also a mapping property before imposing the fiber condition.
In unbounded DGCAs over $\QQ$ one has
\[
 \Hom_{A/\DGCA}\bigl(\Cyc_W(M),N\bigr)
       \cong \Hom_{\DGCA}\bigl(M,\Tot_A(N)\bigr).
\]
For a free graded presentation of $M$, expand the image of each
generator in the finite basis $t_I$ as above, retaining coefficients
in all degrees. Equality of differentials imposes
\eqref{eq:sullivan-cyc-differential}; relations in a presentation
impose their coefficients as relations. This proves the bijection
also for a general $M$, independently of the presentation. It gives
$\Cyc_W\dashv\Tot_A$ on unbounded algebras. In the characteristic-zero
model structure with surjections as fibrations and quasi-isomorphisms
as weak equivalences \cite{Hinich97}, $\Tot_A$ preserves both
surjections and quasi-isomorphisms: its underlying graded map is
$h\otimes1_B$, and the finite filtration by exterior length has an 
associated graded differential induced by $d_N$. Thus this is a
Quillen adjunction and yields an adjunction of derived functors. This
unrestricted algebraic assertion does not require a topological
identification of the full disconnected cyclification.
\end{remark}

\smallskip 
\paragraph{Acknowledgments}
The work of H.S. was supported by Tamkeen UAE under the NYU Abu Dhabi Research Institute grant CG008.
At later stages of the project, the authors acknowledge access to ChatGPT through OpenAI's ChatGPT for Academic Researchers program, which they
used to assist with refining arguments, checking proofs, and polishing the exposition. The authors take 
full responsibility for the content of the paper.


\medskip 
\noindent  Hisham Sati, {\it Mathematics, Division of Science, and 
\\
\indent Center for Quantum and Topological Systems (CQTS),  NYUAD Research Institute, 
\\
\indent New York University Abu Dhabi, UAE, and 
\\
\indent The Courant Institute for Mathematical Sciences, NYU, NY, USA.}
\\
\indent {\tt hsati@nyu.edu}
\\
\\
\noindent  Alexander A. Voronov, {\it School of Mathematics, University of Minnesota, Minneapolis, MN 55455, USA, and
\\
\indent Kavli IPMU (WPI), UTIAS, University of Tokyo, Kashiwa, Chiba 277-8583, Japan.}
\\
\indent {\tt voronov@umn.edu}

\end{document}